\documentclass[a4paper,11pt]{article}

\usepackage{amsmath,amssymb,amsfonts,mathrsfs}
\usepackage{algorithmic}
\usepackage{algorithm}

\usepackage{graphicx}
\usepackage{color}

\usepackage{xcolor}

\usepackage{tikz}
\usetikzlibrary{intersections,calc,arrows.meta}

\usepackage[non-sorted-cites,initials,alphabetic,nobysame]{amsrefs}

\usepackage[%
    colorlinks=true,
    allcolors =black
]{hyperref}
\usepackage{url}
\usepackage{comment}

\usepackage{amsthm}
\usepackage{aliascnt}
\usepackage{hyperref}
\usepackage{cleveref}

\theoremstyle{definition}

\newtheorem{theorem}{Theorem}[section]
\crefname{theorem}{Theorem}{Theorems}
\Crefname{theorem}{Theorem}{Theorems}

\newaliascnt{lemma}{theorem}

\aliascntresetthe{lemma}
\crefname{lemma}{Lemma}{Lemmas}
\Crefname{lemma}{Lemma}{Lemmas}

\newaliascnt{definition}{theorem}
\newtheorem{definition}[definition]{Definition}
\aliascntresetthe{definition}
\crefname{definition}{Definition}{Definitions}
\Crefname{definition}{Definition}{Definitions}

\newaliascnt{proposition}{theorem}
\newtheorem{proposition}[proposition]{Proposition}
\aliascntresetthe{proposition}
\crefname{proposition}{Proposition}{Propositions}
\Crefname{proposition}{Proposition}{Propositions}

\newaliascnt{corollary}{theorem}
\newtheorem{corollary}[corollary]{Corollary}
\aliascntresetthe{corollary}
\crefname{corollary}{Corollary}{Corollaries}
\Crefname{corollary}{Corollary}{Corollaries}

\newaliascnt{remark}{theorem}
\newtheorem{remark}[remark]{Remark}
\aliascntresetthe{remark}
\crefname{remark}{Remark}{Remarks}
\Crefname{remark}{Remark}{Remarks}

\newaliascnt{example}{theorem}

\aliascntresetthe{example}
\crefname{example}{Example}{Examples}
\Crefname{example}{Example}{Examples}

\newaliascnt{assumption}{theorem}

\aliascntresetthe{assumption}
\crefname{assumption}{Assumption}{Assumptions}
\Crefname{assumption}{Assumption}{Assumptions}

\crefname{maintheorem}{Theorem}{Theorems}
\Crefname{maintheorem}{Theorem}{Theorems}

\newaliascnt{fact}{theorem}

\aliascntresetthe{fact}
\crefname{fact}{Fact}{Facts}
\Crefname{fact}{Fact}{Facts}

\numberwithin{equation}{section}

\crefname{equation}{}{}
\Crefname{equation}{}{}

\crefname{figure}{Figure}{Figures}
\Crefname{figure}{Figure}{Figures}

\crefname{table}{Table}{Tables}
\Crefname{table}{Table}{Tables}

\crefname{algorithm}{Algorithm}{Algorithms}
\Crefname{algorithm}{Algorithm}{Algorithms}

\crefname{section}{Section}{Sections}
\Crefname{section}{Section}{Sections}

\crefname{subsection}{Section}{Sections}
\Crefname{subsection}{Section}{Sections}

\crefname{appendix}{Appendix}{Appendices}
\Crefname{appendix}{Appendix}{Appendices}

\DeclareMathOperator{\Id}{Id}
\DeclareMathOperator{\End}{End}

\DeclareMathOperator{\Ker}{Ker}
\DeclareMathOperator{\Ima}{Im}
\DeclareMathOperator{\Tr}{Tr}

\DeclareMathOperator{\rank}{rank}

\DeclareMathOperator{\Real}{Re}
\newcommand{\adjoint}{*}
\newcommand{\deRham}{\mathrm{dR}}
\newcommand\cE{\mathcal{E}}
\newcommand\RN{\cE}
\newcommand{\ii}{\sqrt{-1}}
\newcommand\cL{\mathcal{L}}
\newcommand\cF{\mathcal{F}}
\newcommand\cG{\mathcal{G}}
\newcommand\cK{\mathcal{K}}
\newcommand\cW{\mathcal{W}}
\newcommand{\Rumin}{\mathrm{R}}
\DeclareMathOperator{\prim}{prim}
\DeclareMathOperator{\vol}{vol}

\DeclareMathOperator{\tr}{tr}
\newcommand{\ep}[1]{\varepsilon (#1)}
\newcommand{\inn}[1]{\iota (#1)}
\newcommand{\bwedge}{{\textstyle\bigwedge}}

\allowdisplaybreaks[1]
\begin{document}

\title{
    Ray--Singer torsion and the Rumin Laplacian on Sasakian manifolds
}
\author{
    Akira Kitaoka\\
    {\normalsize Independent Researcher}\\
    {\normalsize \texttt{akira5kitaoka@gmail.com}}
}
\date{}

\maketitle

\begin{abstract}
	A contact manifold carries two analytic torsions: the Ray-Singer torsion, defined by the de Rham complex, and the contact torsion, defined by the Rumin complex.
	Since the two complexes have the same cohomology, it is natural to ask how the two torsions are related.
	It is known that, when both are normalized by a common basis of the cohomology, the difference of their logarithms is the integral of local invariants of the metric.
	However, this integral has not been determined explicitly in general, and explicit relations have been obtained only in cases such as $3$-dimensional CR Seifert manifolds, the standard CR spheres, and lens spaces.
	In this paper, on a compact Sasakian manifold, we decompose the space of differential forms with values in a flat unitary vector bundle orthogonally into finite-dimensional subspaces preserved by the Laplacians of both complexes, and compare the eigenvalues on each subspace.
	We thereby show that only the subspaces built from harmonic forms contribute to the ratio of the two torsions, and that this ratio is given explicitly in terms of the dimension and the Betti numbers alone.
	In particular, the two torsions coincide when the cohomology vanishes.
\end{abstract}

\section{Introduction}
\label{sec:introduction}

Let $M$ be a compact Riemannian manifold.
Ray and Singer \cite{ray1971rtorsion} defined the analytic torsion of the de Rham complex using the spectral zeta function of the Hodge-de Rham Laplacian, and conjectured that it coincides with the Reidemeister torsion \cite{reidemeister1935uberdeckungen} of a simplicial complex.
This conjecture was proved by Cheeger \cite{cheeger1979analytic} and M\"uller \cite{muller1978analytic}.

On the other hand, on a contact manifold $(M , H)$ there is the Rumin complex $(\cE^{\bullet} (M) , d_{\Rumin})$ induced from the de Rham complex \cite{rumin1994formes}.
The cohomology of the Rumin complex coincides with the de Rham cohomology, and the associated Laplacian is hypoelliptic.
Moreover, Rumin \cite{rumin2000subriemannian} showed that, in the limit where the Riemannian metric is blown up in the direction transverse to the contact distribution (the sub-Riemannian limit), the part of the spectrum of the Hodge-de Rham Laplacian that stays bounded converges to the spectrum of the Laplacian of the Rumin complex.
In this sense the Rumin complex is an analogue of the de Rham complex adapted to the contact structure.
However, the differential $D \colon \cE^n (M) \to \cE^{n+1} (M)$ in the middle degree is a second-order differential operator, and the associated Laplacian is of fourth order.
Rumin and Seshadri \cite{rumin2012analytic} defined the analytic torsion of the Rumin complex (the contact torsion) using the spectral zeta function of this Laplacian.
Since the two complexes have the same cohomology, it is natural to ask, as an analogue of the Cheeger-M\"uller theorem, how the contact torsion is related to the Ray-Singer torsion.
This relation clarifies which part of the contact torsion carries topological information and which part is intrinsic to the contact structure.

We recall the existing work on this problem.
A compact Sasakian manifold whose Reeb vector field generates a locally free circle action is called a CR Seifert manifold \cites{rumin2012analytic,rumin2024topological}.
Rumin and Seshadri \cite{rumin2012analytic} compared the two torsions on $3$-dimensional CR Seifert manifolds.
The author, using the complex obtained by rescaling the differentials of the Rumin complex by constants $a_k$ depending on the degree, obtained $T_{\RN} = n!^{\, \dim H^0} \, T_{\deRham}$ on the standard CR sphere \cite{kitaoka2020analytic} and on lens spaces \cite{kitaoka2022ray}.
Rumin \cite{rumin2024topological} expressed the contact torsion on CR Seifert manifolds of arbitrary dimension in terms of topological and dynamical quantities, and Henningsen \cite{henningsen2026analytic} used this to compute symmetric cases.
All of these results either compute the eigenvalues by representation theory or use the Fourier decomposition with respect to the circle action defined by the Reeb flow.
Therefore they do not apply to Sasakian manifolds without a circle action.
On the other hand, Albin and Quan \cite{albin2019sub} showed that, on a general contact manifold, the difference of the logarithms of the Ray-Singer torsion and the contact torsion (with the normalization of Rumin-Seshadri), both normalized by a common basis of the cohomology (equivalently, the difference of the logarithms of the associated Ray-Singer metrics on the determinant of the cohomology), is given by the integral of local invariants of the metric.
However, this local term has not been determined explicitly in general.
Hence it was not known how the ratio of the contact torsion and the Ray-Singer torsion can be written on a general compact Sasakian manifold, and in particular where the factor $n!$ appearing for spheres and lens spaces comes from.

In this paper we determine this ratio.
To state the main result, we prepare some notation.
Let $n \geq 1$ and let $(M, H, J , \theta )$ be a compact Sasakian manifold of dimension $2n+1$ (\cref{def:sasakian}; it has no boundary, and we do not assume connectedness).
Let $g = d \theta ( - , J - ) + \theta^2$ be the Riemannian metric on $M$.
Let $E \to M$ be a flat unitary vector bundle of rank $r$, that is, the flat bundle associated with a unitary representation $\alpha \colon \pi_1 (M) \to \mathrm{U} (r)$ of the fundamental group, and write $d \colon \Omega^q (M , E) \to \Omega^{q+1} (M , E)$ for the exterior derivative defined by its flat Hermitian connection.
Here $\Omega^q (M , E)$ is the space of $q$-forms with values in $E$.
Let $\Delta_{\deRham} = d d^{\adjoint} + d^{\adjoint} d$ be the Hodge-de Rham Laplacian on $\Omega^q (M , E)$ with respect to $g$ and the Hermitian metric of $E$.
Let $\Delta_{\RN}$ be the fourth-order Rumin Laplacian on $\cE^k (M , E)$ ($0 \leq k \leq n$) defined in \cref{def:rumin-laplacian} with $a_k = 1 / \sqrt{n-k}$ ($k \neq n$) and $a_n = 1$.
For $\Delta = \Delta_{\deRham} |_{\Omega^q (M , E)}$ or $\Delta = \Delta_{\RN} |_{\cE^k (M , E)}$, we put $\zeta (\Delta) (s) := \sum \lambda^{-s}$,
where the sum runs over the nonzero eigenvalues $\lambda$ of $\Delta$ counted with multiplicity (the spectrum of $\Delta_{\RN}$ is discrete by \cref{prop:heat-rumin}).
We then put
\begin{align*}
	\kappa_{\deRham} (s)
	& :=
		\sum_{q=0}^{2n+1} (-1)^q q \, \zeta (\Delta_{\deRham} |_{\Omega^q (M , E)}) (s) ,
	\\
	\kappa_{\RN} (s)
	& :=
		\sum_{k=0}^{n} (-1)^{k+1} (n+1-k) \, \zeta (\Delta_{\RN} |_{\cE^k (M , E)}) (s) .
\end{align*}
These series converge absolutely for $\Real s > n + 1/2$ (\cref{cor:convergence}).
$\kappa_{\deRham}$ and $\kappa_{\RN}$ extend meromorphically to the whole of $\mathbb{C}$ and are holomorphic at $s = 0$ (\cref{prop:heat}, \cref{prop:heat-rumin}).
Let $b_k := \dim H^k (M ; E)$ be the dimension of the de Rham cohomology with coefficients in $E$, and define the Ray-Singer torsion by $T_{\deRham} := \exp ( \kappa_{\deRham} ' (0) / 2 )$.

\begin{theorem}
	\label{thm:main}
	Let $n \geq 1$, let $(M, H, J , \theta )$ be a compact Sasakian manifold of dimension $2n+1$, and let $E$ be a flat unitary vector bundle on $M$.
	Then $\kappa_{\RN} (s)$ extends meromorphically to a domain containing a neighborhood of $s = 0$, and $\kappa_{\deRham} (s) - \kappa_{\RN} (s)$ is holomorphic near $s = 0$.
	In particular, $\kappa_{\RN}$ is holomorphic at $s = 0$, and the contact torsion $T_{\RN} := \exp ( \kappa_{\RN} ' (0) / 2 )$ is defined.
	Moreover,
	\begin{align}
		\kappa_{\deRham} (0) - \kappa_{\RN} (0)
		& =
			\sum_{k=0}^{n} (-1)^k (n-k) \, b_k ,
		\label{eq:main-value}
		\\
		\kappa_{\deRham} ' (0) - \kappa_{\RN} ' (0)
		& =
			- 2 \sum_{k=0}^{n} (-1)^k b_k \log \bigl( (n-k)! \bigr)
		\label{eq:main-derivative}
	\end{align}
	hold.
	Therefore
	\begin{align}
		T_{\RN}
		=
			\prod_{k=0}^{n} \bigl( (n-k)! \bigr)^{(-1)^k b_k}
			\, T_{\deRham} .
		\label{eq:main-torsion}
	\end{align}
\end{theorem}

\cref{thm:main} yields the following consequences for the existing results.
\begin{itemize}
	\item
	It recovers $T_{\RN} = n!^{\, \dim H^0} \, T_{\deRham}$, which was obtained for spheres \cite{kitaoka2020analytic} and lens spaces \cite{kitaoka2022ray}.
	The factor $n!$ comes from the Betti number $b_0$, and in general it becomes $\prod_k ( (n-k)! )^{(-1)^k b_k}$.
	\item
	For $n = 1$, we have $T_{\RN} = T_{\deRham}$ on every compact $3$-dimensional Sasakian manifold.
	Rumin and Seshadri \cite{rumin2012analytic} showed this in the case with a circle action (CR Seifert manifolds), with a convention for the torsion different from ours.
	By \cref{thm:main}, the assumption of a circle action is unnecessary.
	\item
	If $E$ is acyclic, that is, $H^k (M ; E) = 0$ for all $k$, then $T_{\RN} = T_{\deRham}$ in every dimension.
	\item
	In the result of Albin and Quan \cite{albin2019sub}, the difference of the logarithms of the Ray-Singer metric and the contact Ray-Singer metric with the normalization of Rumin-Seshadri is given as a local term, but its value was not known.
	As for the difference caused by changing the normalization $a_k$ (see equation (4) of that paper), when the torsions are compared as numbers, a term given by the Betti numbers appears in addition to a local term (\cref{sec:albin-quan}).
	\cref{thm:main} shows that on Sasakian manifolds (with the normalization $a_k$ of \cref{def:rumin-laplacian}) the difference contains no local term and is determined by the Betti numbers alone (on Sasakian manifolds the harmonic forms of the two Laplacians coincide \cite{kitaoka2022harmonic}, so the comparison of the metrics reduces to that of the torsions; see \cref{sec:albin-quan}).
	\item
	Rumin \cite{rumin2024topological} expressed the contact torsion in terms of topological and dynamical quantities in the case with a circle action (CR Seifert manifolds).
	Combined with \cref{thm:main}, the Ray-Singer torsion of a CR Seifert manifold is also expressed, under the assumption of \cref{cor:seifert}, by the same quantities and the Betti numbers.
	Moreover, the identity $\kappa_{\RN} (0) = \sum_k (-1)^k (n-k+1) b_k$ of \cref{rem:kappa-E-zero} gives the equality shown by Rumin on CR Seifert manifolds, including the case without a circle action.
\end{itemize}

As an application of \cref{thm:main} we obtain the following.
Define the Ray-Singer metric on $\det H^{\bullet} (M ; E)$ by $\| - \|_{\deRham} := T_{\deRham}^{-1} | - |_{L_2}$,
where $| - |_{L_2}$ is the $L_2$ metric obtained by representing cohomology classes by $\Delta_{\deRham}$-harmonic forms.
Similarly, define the contact Ray-Singer metric on the determinant of the cohomology of the Rumin complex in all degrees $0 \leq k \leq 2n+1$ (which is naturally isomorphic to $H^{\bullet} (M ; E)$ \cite{rumin1994formes}) by $\| - \|_{\RN} := T_{\RN}^{-1} | - |_{L_2 (\cE^{\bullet})}$ \cites{rumin2012analytic,kitaoka2022ray}, where $| - |_{L_2 (\cE^{\bullet})}$ is the $L_2$ metric obtained by representing cohomology classes by harmonic forms of the Rumin Laplacian in all degrees (\cref{def:rumin-laplacian}).

\begin{corollary}
	\label{cor:metric}
	Under the setting of \cref{thm:main}, via the natural isomorphism $\det H^{\bullet} ( \cE^{\bullet} (M , E) ) \cong \det H^{\bullet} (M ; E)$ we have
	\begin{align*}
		\| - \|_{\RN} = \prod_{k=0}^{n} \bigl( (n-k)! \bigr)^{- (-1)^k b_k} \, \| - \|_{\deRham} .
	\end{align*}
	In particular, $\| - \|_{\RN}$ does not depend on the Sasakian structure $(H , J , \theta)$ and is determined by $M$ and $E$ alone.
\end{corollary}

\begin{corollary}
	\label{cor:acyclic}
	Under the setting of \cref{thm:main}, if $E$ is acyclic, then $T_{\RN} (M , E)$ equals the Reidemeister torsion of $(M , E)$.
	In particular, $T_{\RN} (M , E)$ is a topological invariant independent of the Sasakian structure $(H , J , \theta)$.
\end{corollary}

Furthermore, on CR Seifert manifolds the Ray-Singer torsion can be computed explicitly.
Let $M$ be a CR Seifert manifold, and let $N := M / S^1$ be the orbit space of the locally free circle action generated by the Reeb vector field $T$.
We may assume that the circle action is effective.
Since the action is locally free, the isotropy group of each point is a finite cyclic group.
We call its order the order of the orbit through that point, and we call an orbit exceptional if its order is at least $2$.
We assume that there are only finitely many exceptional orbits (this is automatic for $n = 1$).
Let $f$ be a generic (non-exceptional) orbit, let $f_1 , \ldots , f_l$ be the exceptional orbits (of orders $\alpha_i$), and let $N^*$ be $N$ with the points corresponding to the exceptional orbits removed.
Put $\ell (f) := \int_f \theta$.
Let $E$ be the flat bundle associated with a unitary representation $\rho \colon \pi_1 (M) \to \mathrm{U} (r)$; for $\gamma = f , f_i$ let $V_{\gamma}^1 := \Ker ( \rho (\gamma) - \Id )$, and let $\rho (\gamma)^{\perp}$ be the restriction of $\rho (\gamma)$ to $( V_{\gamma}^1 )^{\perp}$.

\begin{corollary}
	\label{cor:seifert}
	Under the above setting, put $\chi' := \sum_{k=0}^{n} (-1)^k (n+1-k) b_k$. Then
	\begin{align*}
		T_{\deRham} (M , E)
		& =
			\Biggl( \prod_{k=0}^{n} \bigl( (n-k)! \bigr)^{- (-1)^k b_k} \Biggr)
			\, \ell (f)^{\chi'}
			\, \bigl| \det ( \rho (f)^{\perp} - \Id ) \bigr|^{\chi (N^*)}
		\\
		& \qquad \times
			\Biggl( \prod_{i=1}^{l} \frac{ | \det ( \rho (f_i)^{\perp} - \Id ) | }{ \alpha_i^{\dim V_{f_i}^1} } \Biggr) .
	\end{align*}
\end{corollary}

When $E$ is acyclic, the right-hand side of \cref{cor:seifert} coincides with Fried's formula for the Reidemeister torsion \cite{fried1988counting}*{p.~198} (see \cite{rumin2024topological}).
\cref{cor:seifert} gives the Ray-Singer torsion (hence, by the Cheeger-M\"uller theorem, the Reidemeister torsion) in terms of the data of closed orbits and the Betti numbers, also when the cohomology does not vanish.

\cref{cor:metric,cor:acyclic} extend the results of \cite{kitaoka2022ray} on lens spaces to general compact Sasakian manifolds.
The proofs are given in \cref{subsec:proof-corollaries}.

We explain the idea of the proof of \cref{thm:main}.
We do not compute all eigenvalues of the two Laplacians; instead we compare them on finite-dimensional subspaces (multiplets) common to both.
The multiplets are obtained by applying $L = d \theta \wedge$ and $\theta \wedge$ to joint eigenforms of the Rumin complex, and the space of $L_2$ differential forms is their orthogonal direct sum (\cref{thm:multiplet-decomposition}).
Computing the eigenvalues on each multiplet, we find that in $\kappa_{\deRham} - \kappa_{\RN}$ the contribution of the multiplets of harmonic forms gives the right-hand sides of (\ref{eq:main-value}) and (\ref{eq:main-derivative}), and the contribution of each of the remaining multiplets has a zero of order $2$ at $s = 0$.
However, the sum of the remaining contributions converges only for large $\Real s$, so its value at the origin cannot be read off directly.
We therefore rearrange this sum into a sum over the spectrum of an elliptic differential operator (\cref{prop:resummation}), and, using that in odd dimensions its zeta function is holomorphic at the integers, we show that it has a zero of order $2$ at the origin.
Since this argument does not use a circle action, it applies also to Sasakian manifolds without a circle action.

The paper is organized as follows.
In \cref{sec:preliminaries} we prepare basic facts on contact manifolds, the Rumin complex, and Sasakian manifolds.
In \cref{sec:adjoint} we prove Kähler-type identities satisfied by the rescaled Rumin differentials.
In \cref{sec:eigen-rumin} we decompose $\cE^k (M)$ into eigenspaces of the Rumin Laplacian.
In \cref{sec:eigen-comparison} we construct the decomposition into multiplets and compare the eigenvalues of the two Laplacians on each multiplet.
In \cref{sec:torsion} we prove \cref{thm:main}.

\section{Related works}
\label{sec:related-works}

We list related works other than those mentioned in the introduction.

Case \cite{case2025bigraded} constructed, in terms of differential forms, the bigraded Rumin complex, obtained by introducing a bigrading on the Rumin complex from the CR structure, developed its Hodge theory, and applied it to the topology of Sasakian manifolds, among other things.

The author \cite{kitaoka2022harmonic} showed that on compact Sasakian manifolds the kernel of $\Delta_{\RN}$ coincides with the kernel of $\Delta_{\deRham}$.
In this paper we compare not only the kernels but all eigenvalues.

\section{Preliminaries}
\label{sec:preliminaries}

\subsection{Contact manifolds and the Rumin complex}
\label{subsec:contact}

\paragraph{Notation.}
Let $M$ be a smooth manifold of dimension $2n+1$ ($n \geq 1$), and let $H$ be a subbundle of $TM$ of corank $1$.
If there exists a $1$-form $\theta$ with $\Ker \theta = H$ and $\theta \wedge (d \theta)^n \neq 0$, then $(M, H)$ is called an orientable contact manifold and $\theta$ is called a contact form.
The Reeb vector field of $\theta$ is the unique vector field $T$ satisfying $\theta (T) = 1$ and $\iota_T d \theta = 0$.
If $J \in \End (TM)$ satisfies $J T = 0$ and $J^2 = -1$ on $H$, and the bilinear form $d \theta ( - , J - )$ on $H$ is symmetric and positive definite, then $J$ is called an almost complex structure associated with $\theta$.
In this case we define a Riemannian metric $g$ on $M$ by
\begin{align*}
	g (X , Y) := d \theta (X , J Y) + \theta (X) \theta (Y)
	\qquad (X , Y \in TM) .
\end{align*}
$H$ and $T$ are orthogonal with respect to $g$, and $T$ is a unit vector.
On $H$ we have $d \theta (X , Y) = g (J X , Y)$.

Let $E \to M$ be a Hermitian vector bundle of rank $r$, and let $\nabla^E$ be a flat Hermitian connection.
This is the same as considering the flat bundle associated with a unitary representation $\alpha \colon \pi_1 (M) \to \mathrm{U} (r)$ of the fundamental group (a flat unitary vector bundle).
Let $\Omega^{q} (M , E) := C^{\infty} ( M , {\bwedge}^q T^* M \otimes E )$ be the space of $q$-forms with values in $E$, and write $d \colon \Omega^q (M , E) \to \Omega^{q+1} (M , E)$ for the exterior derivative defined by $\nabla^E$.
Since $\nabla^E$ is flat, $d^2 = 0$.
From $g$ and the Hermitian metric of $E$ we define a Hermitian metric $\langle - , - \rangle$ on ${\bwedge}^{\bullet} T^* M \otimes E$ (linear in the first variable).
Since $\nabla^E$ is a flat Hermitian connection, near each point we can take an orthonormal frame $s_1 , \ldots , s_r$ which is parallel with respect to $\nabla^E$.
We call it a parallel frame of $E$.
Writing $\omega = \sum_i \omega_i \otimes s_i$ in a parallel frame, we have $d \omega = \sum_i d \omega_i \otimes s_i$ and $\langle \omega , \eta \rangle = \sum_i \langle \omega_i , \eta_i \rangle$.
For $1$-forms $\phi_1 , \ldots , \phi_q$ and vectors $X_1 , \ldots , X_q$ we use the convention $\phi_1 \wedge \cdots \wedge \phi_q (X_1 , \ldots , X_q) := \det ( \phi_i (X_j) )$.
Then, for the dual basis $\{ e^i \}$ of an orthonormal basis $\{ e_i \}$ for $g$, $\{ e^{i_1} \wedge \cdots \wedge e^{i_q} \}_{i_1 < \cdots < i_q}$ is an orthonormal basis.
When $M$ is compact, we define the $L_2$ inner product by $( \phi , \psi ) := \int_M \langle \phi , \psi \rangle \, d \vol_g$,
where $d \vol_g = \theta \wedge (d \theta)^n / n!$ (we check this after (\ref{eq:L-Lambda-basis})).
We write $A^{\adjoint}$ for the formal adjoint of an operator $A$ with respect to the $L_2$ inner product.
We write $\ep{\xi} = \xi \wedge$ for the exterior product by a $1$-form $\xi$, and $\inn{X}$ for the interior product by a vector $X$.

Put $H^* := \{ \xi \in T^* M \mid \xi (T) = 0 \}$,
and let $\Omega_H^k (M , E) := C^{\infty} ( M , {\bwedge}^k H^* \otimes E )$ be the space of horizontal $k$-forms.
There is an orthogonal decomposition
\begin{align}
	\Omega^k (M , E) = \Omega_H^k (M , E) \oplus \theta \wedge \Omega_H^{k-1} (M , E) ,
	\label{eq:horizontal-vertical}
\end{align}
and $\theta \wedge \colon \Omega_H^{k-1} (M , E) \to \theta \wedge \Omega_H^{k-1} (M , E)$ is pointwise isometric.
For $\alpha \in \Omega_H^k (M , E)$ we put
\begin{align*}
	d_H \alpha := d \alpha - \theta \wedge \iota_T d \alpha \in \Omega_H^{k+1} (M , E) ,
\end{align*}
and let $L := \ep{d \theta}$ and $\Lambda := L^{\adjoint}$ (the pointwise adjoint).
Let $\cL_T := \iota_T d + d \, \iota_T$ be the Lie derivative along $T$ (covariant with respect to $\nabla^E$).
In a parallel frame, $d_H$, $L$, $\Lambda$, and $\cL_T$ all act on each component $\omega_i$ by the same formulas as in the case where $E$ is trivial.

\begin{proposition}[\cite{rumin2000subriemannian}*{p.~409, (1); p.~415, (4)}]
	\label{prop:d-decomposition}
	For $\beta , \gamma \in \Omega_H^{\bullet} (M , E)$ we have
	\begin{align}
		d ( \beta + \theta \wedge \gamma )
		=
			( d_H \beta + L \gamma )
			+ \theta \wedge ( \cL_T \beta - d_H \gamma ) .
		\label{eq:d-matrix}
	\end{align}
	Moreover, on $\Omega_H^{\bullet} (M , E)$,
	\begin{align}
		d_H^2 = - L \cL_T ,
		\qquad
		[ \cL_T , d_H ] = 0 ,
		\qquad
		[ d_H , L ] = 0 .
		\label{eq:dH-relations}
	\end{align}
\end{proposition}

The case with values in $E$ is the same as the trivial case, by looking at each component in a parallel frame.

\begin{proposition}[Lefschetz decomposition]
	\label{prop:lefschetz}
	Let $x \in M$, and put ${\bwedge}^k := {\bwedge}^k H_x^* \otimes E_x$ and
	${\bwedge}_{\prim}^k := \{ \alpha \in {\bwedge}^k \mid \Lambda \alpha = 0 \}$.
	\begin{enumerate}
		\item[{\rm (1)}]
		On ${\bwedge}^k$ we have $[ L , \Lambda ] = k - n$.
		\item[{\rm (2)}]
		For $\alpha \in {\bwedge}_{\prim}^j$ and $r \geq 0$ we have
		$\Lambda L^{r+1} \alpha = (r+1) (n-j-r) L^r \alpha$, and
		for $\beta \in {\bwedge}_{\prim}^j$,
		\begin{align}
			\langle L^r \alpha , L^r \beta \rangle
			=
				\frac{ r! \, (n-j)! }{ (n-j-r)! } \langle \alpha , \beta \rangle
			\qquad ( r \leq n - j ) .
			\label{eq:norm-Lr}
		\end{align}
		In particular, ${\bwedge}_{\prim}^j = 0$ ($j > n$), and for $\alpha \neq 0$ we have $L^r \alpha \neq 0 \iff r \leq n - j$.
		\item[{\rm (3)}]
		There is an orthogonal decomposition ${\bwedge}^k = \bigoplus_{r \geq \max \{ 0 , k-n \}} L^r {\bwedge}_{\prim}^{k-2r}$.
		\item[{\rm (4)}]
		$L \colon {\bwedge}^{j} \to {\bwedge}^{j+2}$ is injective for $j \leq n-1$, and $\Lambda \colon {\bwedge}^{n+1} \to {\bwedge}^{n-1}$ is bijective.
		In ${\bwedge}^n$ we have $\Ker L = {\bwedge}_{\prim}^n$.
	\end{enumerate}
\end{proposition}

This is the same linear algebra as the Lefschetz decomposition in Kähler geometry, and reduces, componentwise in $E_x$, to the case $E_x = \mathbb{C}$ (cf.~\cite{bertin2002introduction}).
Concretely, take an orthonormal basis of $H_x$ with $e_{2j} = J e_{2j-1}$ ($1 \leq j \leq n$), and let $\{ e^a \}$ be its dual basis; then by $d \theta (X , Y) = g (J X , Y)$,
\begin{align}
	d \theta |_{H} = \sum_{j=1}^n e^{2j-1} \wedge e^{2j} ,
	\quad
	L = \sum_j \ep{e^{2j-1}} \ep{e^{2j}} ,
	\quad
	\Lambda = \sum_j \inn{e_{2j}} \inn{e_{2j-1}} .
	\label{eq:L-Lambda-basis}
\end{align}
In particular $\theta \wedge (d \theta)^n / n! = \theta \wedge e^1 \wedge \cdots \wedge e^{2n}$, so $d \vol_g = \theta \wedge (d \theta)^n / n!$.

\begin{definition}
	\label{def:rumin-complex}
	For $0 \leq k \leq n$ let $\cE^k (M , E) := C^{\infty} ( M , {\bwedge}_{\prim}^k H^* \otimes E )$, and
	put $\cE^{n+1} (M , E) := \theta \wedge \cE^n (M , E)$.
	Let $P \colon \Omega_H^{k} (M , E) \to \cE^k (M , E)$ ($k \leq n$) be the pointwise orthogonal projection, extended to $\Omega^k (M , E)$ by mapping the second component of (\ref{eq:horizontal-vertical}) to $0$.
	For $0 \leq k \leq n - 1$ we put $d_{\Rumin} := P \circ d \colon \cE^k (M , E) \to \cE^{k+1} (M , E)$.
	By (\ref{eq:d-matrix}), $d_{\Rumin} = P \circ d_H$ on $\cE^k (M , E)$.
\end{definition}

\begin{proposition}[\cite{rumin1994formes}]
	\label{prop:D}
	For $\phi \in \cE^n (M , E)$ there exists a unique $\alpha \in \Omega_H^{n-1} (M , E)$ with $\theta \wedge d ( \phi + \theta \wedge \alpha ) = 0$,
	namely $\alpha = - L^{-1} d_H \phi$,
	where $L^{-1}$ is the inverse of the isomorphism $L \colon {\bwedge}^{n-1} H^* \to {\bwedge}^{n+1} H^*$ of \cref{prop:lefschetz} (4).
	Then
	\begin{align}
		D \phi
		:= d ( \phi + \theta \wedge \alpha )
		= \theta \wedge \bigl( \cL_T \phi + d_H L^{-1} d_H \phi \bigr)
		\label{eq:D}
	\end{align}
	belongs to $\cE^{n+1} (M , E)$.
	Moreover, $D d_{\Rumin} \psi = 0$ for $\psi \in \cE^{n-1} (M , E)$.
\end{proposition}

Rumin \cite{rumin1994formes} defined $\cE^k (M , E)$ in all degrees to construct a complex $(\cE^{\bullet} (M , E) , d_{\Rumin})$ (the Rumin complex), and showed that its cohomology coincides with the de Rham cohomology and that the associated Laplacian is hypoelliptic.
Here, for $k \geq n+1$, $\cE^k (M , E) := \{ \alpha \in \Omega^k (M , E) \mid \theta \wedge \alpha = 0 , \ d \theta \wedge \alpha = 0 \}$ (for $k = n+1$ this coincides with \cref{def:rumin-complex}) and $d_{\Rumin} := d$ on $\cE^k (M , E)$, and the differential from $\cE^n (M , E)$ to $\cE^{n+1} (M , E)$ is $D$.

\begin{definition}
	\label{def:rumin-laplacian}
	Let $a_k := 1 / \sqrt{|n-k|}$ ($0 \leq k \leq 2n+1$, $k \neq n$) and $a_n := 1$, and on $\cE^k (M , E)$ put
	$d_{\RN} := a_k d_{\Rumin}$ ($k \neq n$).
	When $M$ is compact, we define the Rumin Laplacian on $\cE^k (M , E)$ ($0 \leq k \leq 2n+1$) by
	\begin{align*}
		\Delta_{\RN}
		:=
		\begin{cases}
			( d_{\RN} d_{\RN}^{\adjoint} )^2 + ( d_{\RN}^{\adjoint} d_{\RN} )^2 & ( k \neq n , n+1 ) ,
			\\
			( d_{\RN} d_{\RN}^{\adjoint} )^2 + D^{\adjoint} D & ( k = n ) ,
			\\
			D D^{\adjoint} + ( d_{\RN}^{\adjoint} d_{\RN} )^2 & ( k = n+1 ) .
		\end{cases}
	\end{align*}
	Here $d_{\RN}^{\adjoint}$ and $D^{\adjoint}$ are the formal adjoints with respect to the $L_2$ inner product, and we set $d_{\RN}^{\adjoint} = 0$ on $\cE^0 (M , E)$.
\end{definition}

\begin{remark}
	Taking $a_k = 1$ for all $k$ corresponds to the Laplacian of Rumin and Seshadri \cite{rumin2012analytic}.
	The $a_k$ of \cref{def:rumin-laplacian} are the same as those of \cites{kitaoka2020analytic,kitaoka2022harmonic} and of Rumin \cite{rumin2024topological} (equation (19) of that paper).
	This choice of $a_k$ is necessary for the identities of \cref{prop:kahler-rumin} to hold.
\end{remark}

\subsection{Sasakian manifolds}
\label{subsec:sasakian}

\begin{definition}
	\label{def:sasakian}
	Let $(M, H)$ be an orientable contact manifold, $\theta$ a contact form, and $J$ an almost complex structure associated with $\theta$.
	Put $H^{1,0} := \{ X - \ii J X \mid X \in H \} \subset H \otimes \mathbb{C}$.
	If $[ C^{\infty} (M , H^{1,0}) , C^{\infty} (M , H^{1,0}) ] \subset C^{\infty} (M , H^{1,0})$ and $\cL_T J = 0$, then $(M , H , J , \theta)$ is called a Sasakian manifold.
\end{definition}

In the rest of this subsection, let $(M , H , J , \theta)$ be a Sasakian manifold.
Let $H^{0,1} := \overline{H^{1,0}}$, and in $H^* \otimes \mathbb{C}$ put $H^{*1,0} := ( H^{0,1} )^{\perp}$ and $H^{*0,1} := ( H^{1,0} )^{\perp}$ (annihilators).
Put ${\bwedge}^{p,q} H^* := {\bwedge}^p H^{*1,0} \otimes {\bwedge}^q H^{*0,1}$ and $\Omega_H^{p,q} (M , E) := C^{\infty} (M , {\bwedge}^{p,q} H^* \otimes E)$.
${\bwedge}^k H^* \otimes \mathbb{C} = \bigoplus_{p+q=k} {\bwedge}^{p,q} H^*$ is an orthogonal decomposition, and $L$ maps type $(p,q)$ to type $(p+1 , q+1)$.

For a unit vector $X \in H$ we put $Z := ( X - \ii J X ) / \sqrt{2} \in H^{1,0}$.
Take a local orthonormal frame $\{ e_a \}_{a=1}^{2n}$ of $H$ with $e_{2j} = J e_{2j-1}$, and put
$Z_j := ( e_{2j-1} - \ii e_{2j} ) / \sqrt{2}$ and
$\theta^j := ( e^{2j-1} + \ii e^{2j} ) / \sqrt{2}$.
$\{ Z_j \}$ is a frame of $H^{1,0}$, $\{ \theta^j \}$ is its dual frame ($\theta^j (Z_k) = \delta_{jk}$, $\theta^j ( \overline{Z_k} ) = 0$), and $\{ \theta^j \}$ is a frame of $H^{*1,0}$.
We call such $\{ Z_j \}$ a unitary frame of $H^{1,0}$.
The following two identities are immediate by comparing the components of the tensor products:
\begin{align}
	\begin{split}
		\sum_{a=1}^{2n} e^a \otimes e_a
		& =
			\sum_{j=1}^{n} \bigl( \theta^j \otimes Z_j + \overline{\theta^j} \otimes \overline{Z_j} \bigr) ,
		\\
		\sum_{a=1}^{2n} e_a \otimes e_a
		& =
			\sum_{j=1}^{n} \bigl( Z_j \otimes \overline{Z_j} + \overline{Z_j} \otimes Z_j \bigr) .
	\end{split}
	\label{eq:unitary-frame}
\end{align}

Tanaka \cite{tanaka1975differential} and Webster \cite{webster1978pseudo} proved the existence and uniqueness of a canonical linear connection on $TM$ characterized by the following properties.

\begin{definition}[Tanaka-Webster connection \cite{tanaka1975differential}*{Proposition 3.1}, \cite{webster1978pseudo}*{Theorem 1.1}]
	\label{def:tanaka-webster}
	There exists a unique linear connection $\nabla$ on $TM$ satisfying the following (i) and (ii).
	It is called the Tanaka-Webster connection of $(M , H , J , \theta)$.
	\begin{enumerate}
		\item[{\rm (i)}]
		$\nabla$ preserves $H$, and $\nabla T = 0$, $\nabla J = 0$, $\nabla g = 0$.
		\item[{\rm (ii)}]
		The torsion tensor $\mathrm{Tor} (X , Y) := \nabla_X Y - \nabla_Y X - [X , Y]$ of $\nabla$ satisfies, for $X , Y \in H$,
		\begin{align*}
			\mathrm{Tor} (X , Y) = d \theta (X , Y) \, T ,
			\qquad
			\mathrm{Tor} (T , J X) = - J \, \mathrm{Tor} (T , X) .
		\end{align*}
	\end{enumerate}
\end{definition}

In particular, for $X , Y \in H$ we have $\mathrm{Tor} (X , Y) \in \mathbb{R} T$, and $\mathrm{Tor} (T , X) \in H$.
The latter follows from $\nabla_T X - \nabla_X T \in H$, which holds by (i), and $\theta ( [T , X] ) = - d \theta (T , X) = 0$.
In what follows, $\nabla$ also denotes the connection on ${\bwedge}^{\bullet} T^* M \otimes E$ induced from $\nabla$ and $\nabla^E$.
In a parallel frame of $E$, $\nabla$ acts componentwise.
By (i) we have $\nabla \theta = 0$ and $\nabla ( d \theta ) = 0$ (since $d \theta (X , Y) = g (J X , Y)$ on $H$ and $\iota_T d \theta = 0$),
and $\nabla$ preserves $\Omega_H^{p,q} (M , E)$ and commutes with $L$, $\Lambda$, and $P$.

\begin{proposition}
	\label{prop:dH-connection}
	For $\alpha \in \Omega_H^{\bullet} (M , E)$ and a local orthonormal frame $\{ e_a \}$ of $H$,
	\begin{align}
		d_H \alpha = \sum_{a} \ep{e^a} \nabla_{e_a} \alpha ,
		\qquad
		d_H^{\adjoint} \alpha = - \sum_{a} \inn{e_a} \nabla_{e_a} \alpha .
		\label{eq:dH-nabla}
	\end{align}
	Here $d_H^{\adjoint}$ is the formal adjoint of $d_H \colon \Omega_H^{\bullet} (M , E) \to \Omega_H^{\bullet + 1} (M , E)$ with respect to the $L_2$ inner product.
\end{proposition}

A similar formula for $(0,q)$-forms (an expression of $\bar{\partial}_b$ and its formal adjoint by the canonical connection) can be found in \cite{tanaka1975differential}*{\S 5.1}.

\begin{proof}
	Working componentwise in a parallel frame of $E$, it suffices to treat the case where $E$ is the trivial line bundle.
	Moreover, $\sum_a \ep{e^a} \nabla_{e_a}$ and $\sum_a \inn{e_a} \nabla_{e_a}$ do not depend on the choice of the orthonormal frame of $H$ (since $\sum_a e^a \otimes e_a$ is the identity map on $H$).

	We show the first formula.
	For a $k$-form $\alpha$ and vector fields $X_0 , \ldots , X_k$, rewriting the formula for the exterior derivative by $[X_i , X_j] = \nabla_{X_i} X_j - \nabla_{X_j} X_i - \mathrm{Tor} (X_i , X_j)$, we obtain
	\begin{align*}
		d \alpha (X_0 , \ldots , X_k)
		& =
			\sum_{i} (-1)^i ( \nabla_{X_i} \alpha ) ( X_0 , \ldots , \widehat{X_i} , \ldots , X_k )
		\\
		&
			+ \sum_{i < j} (-1)^{i+j+1} \alpha \bigl( \mathrm{Tor} (X_i , X_j) , X_0 , \ldots , \widehat{X_i} , \ldots , \widehat{X_j} , \ldots , X_k \bigr) .
	\end{align*}
	Let $\alpha \in \Omega_H^k (M)$ and $X_0 , \ldots , X_k \in H$.
	By \cref{def:tanaka-webster} (ii), $\mathrm{Tor} (X_i , X_j) \in \mathbb{R} T$, and since $\inn{T} \alpha = 0$ the second term vanishes.
	On the other hand, by $\nabla T = 0$ we have $\inn{T} \nabla_X \alpha = \nabla_X ( \inn{T} \alpha ) = 0$, so $\nabla_{e_a} \alpha \in \Omega_H^k (M)$ and $\sum_a \ep{e^a} \nabla_{e_a} \alpha \in \Omega_H^{k+1} (M)$.
	Its evaluation at $X_0 , \ldots , X_k \in H$ equals the first term above.
	Since $d_H \alpha$ is the horizontal component of $d \alpha$ and a horizontal form is determined by its values on $H$, we obtain the first formula.

	We show the second formula.
	First we show that, for a horizontal vector field $X$ (possibly complex valued), the divergence defined by $\cL_X d \vol_g = ( \operatorname{div} X ) \, d \vol_g$ is
	\begin{align}
		\operatorname{div} X = \sum_a g ( \nabla_{e_a} X , e_a ) .
		\label{eq:div-TW}
	\end{align}
	By (i), $\nabla \theta = 0$ and $\nabla ( d \theta ) = 0$, so $\nabla ( d \vol_g ) = 0$.
	Hence, for $m = 2n+1$ vector fields $Y_1 , \ldots , Y_m$,
	\begin{align*}
		( \cL_X d \vol_g ) ( Y_1 , \ldots , Y_m )
		& =
			\sum_i d \vol_g ( \ldots , \nabla_X Y_i - [X , Y_i] , \ldots )
		\\
		& =
			\sum_i d \vol_g ( \ldots , \nabla_{Y_i} X + \mathrm{Tor} (X , Y_i) , \ldots ) ,
	\end{align*}
	and $\operatorname{div} X$ is the trace of $Y \mapsto \nabla_Y X + \mathrm{Tor} (X , Y)$.
	We compute this trace in the orthonormal frame $\{ e_a \} \cup \{ T \}$.
	By \cref{def:tanaka-webster} (ii), $\mathrm{Tor} (X , e_a) \in \mathbb{R} T$ is orthogonal to $e_a$, and $\mathrm{Tor} (X , T) = - \mathrm{Tor} (T , X) \in H$.
	Also, by (i), $\nabla_T X \in H$.
	Hence the $T$-component and the contribution of the torsion vanish, and we obtain (\ref{eq:div-TW}).

	Let $\alpha \in \Omega_H^k (M)$ and $\beta \in \Omega_H^{k+1} (M)$, one of which has compact support, and consider the horizontal vector field $X := \sum_a \langle \alpha , \inn{e_a} \beta \rangle \, e_a$ (independent of the choice of frame).
	Fix a point $x_0$.
	Since $\nabla$ preserves $H$ and $g$, we can choose the orthonormal frame $\{ e_a \}$ of $H$ so that $\nabla e_a = 0$ at $x_0$ (by parallel transport along radial directions from $x_0$).
	Then at $x_0$, by (\ref{eq:div-TW}), the metric compatibility of $\nabla$, and $\langle \ep{e^a} \gamma , \beta \rangle = \langle \gamma , \inn{e_a} \beta \rangle$,
	\begin{align*}
		\operatorname{div} X
		=
			\sum_a e_a \langle \alpha , \inn{e_a} \beta \rangle
		=
			\Bigl\langle \sum_a \ep{e^a} \nabla_{e_a} \alpha , \beta \Bigr\rangle
			+ \Bigl\langle \alpha , \sum_a \inn{e_a} \nabla_{e_a} \beta \Bigr\rangle .
	\end{align*}
	Since both sides are independent of the choice of frame, this identity holds on $M$.
	From $\int_M \operatorname{div} X \, d \vol_g = \int_M d ( \inn{X} d \vol_g ) = 0$ and the first formula, we get
	$( d_H \alpha , \beta ) = - \bigl( \alpha , \sum_a \inn{e_a} \nabla_{e_a} \beta \bigr)$,
	which is the second formula.
\end{proof}

Since $\nabla$ preserves types, by (\ref{eq:dH-nabla}) and (\ref{eq:unitary-frame}), for a unitary frame $\{ Z_j \}$ of $H^{1,0}$ we can decompose
\begin{align}
	d_H = \partial_b + \bar{\partial}_b ,
	\qquad
	\partial_b := \sum_j \ep{\theta^j} \nabla_{Z_j} ,
	\qquad
	\bar{\partial}_b := \sum_j \ep{\overline{\theta^j}} \nabla_{\overline{Z_j}} ,
	\label{eq:del-b}
\end{align}
with $\partial_b \Omega_H^{p,q} (M , E) \subset \Omega_H^{p+1,q} (M , E)$ and $\bar{\partial}_b \Omega_H^{p,q} (M , E) \subset \Omega_H^{p,q+1} (M , E)$.
By the orthogonality of types, their formal adjoints are
\begin{align}
	\partial_b^{\adjoint} = - \sum_j \inn{Z_j} \nabla_{\overline{Z_j}} ,
	\qquad
	\bar{\partial}_b^{\adjoint} = - \sum_j \inn{\overline{Z_j}} \nabla_{Z_j}
	\label{eq:del-b-adjoint}
\end{align}
(rewrite the second formula of (\ref{eq:dH-nabla}) by (\ref{eq:unitary-frame}) and split it by type).

\begin{proposition}
	\label{prop:Lambda-epsilon}
	For a unitary frame $\{ Z_j \}$ of $H^{1,0}$, on ${\bwedge}^{\bullet} H^* \otimes E$ we have
	\begin{align*}
		[ \Lambda , \ep{\overline{\theta^j}} ] = \ii \, \inn{Z_j} ,
		\qquad
		[ \Lambda , \ep{\theta^j} ] = - \ii \, \inn{\overline{Z_j}} .
	\end{align*}
\end{proposition}

This is the same pointwise linear algebra as in Kähler geometry, and can be shown by direct computation in the basis of (\ref{eq:L-Lambda-basis}) (cf.~\cite{bertin2002introduction}).

\begin{proposition}
	\label{prop:LT}
	$\cL_T$ commutes with $J$, $L$, $\Lambda$, $P$, the projections onto types, $d_H$, $\partial_b$, $\bar{\partial}_b$, $\partial_b^{\adjoint}$, and $\bar{\partial}_b^{\adjoint}$, and $\cL_T^{\adjoint} = - \cL_T$ with respect to the $L_2$ inner product.
	In particular, for $\beta , \gamma \in \Omega_H^{\bullet} (M , E)$,
	\begin{align}
		d^{\adjoint} ( \beta + \theta \wedge \gamma )
		=
			( d_H^{\adjoint} \beta - \cL_T \gamma )
			+ \theta \wedge ( \Lambda \beta - d_H^{\adjoint} \gamma ) .
		\label{eq:d-adjoint-matrix}
	\end{align}
\end{proposition}

\begin{proof}
	By $\cL_T \theta = 0$, $\cL_T d \theta = 0$, and $\cL_T J = 0$ we have $\cL_T g = 0$, and in a parallel frame of $E$, $\cL_T$ acts componentwise as the ordinary Lie derivative.
	The remaining assertions follow from this together with (\ref{eq:dH-relations}) and (\ref{eq:d-matrix}).
\end{proof}

\begin{proposition}[(3) is \cite{rumin2000subriemannian}*{p.~415, (5)}]
	\label{prop:kahler-b}
	On $\Omega_H^{\bullet} (M , E)$ the following hold.
	\begin{enumerate}
		\item[{\rm (1)}]
		$\partial_b^2 = 0$, $\bar{\partial}_b^2 = 0$, $\partial_b \bar{\partial}_b + \bar{\partial}_b \partial_b = - L \cL_T$.
		\item[{\rm (2)}]
		$[ L , \partial_b ] = [ L , \bar{\partial}_b ] = 0$, $[ \Lambda , \partial_b^{\adjoint} ] = [ \Lambda , \bar{\partial}_b^{\adjoint} ] = 0$.
		\item[{\rm (3)}]
		$[ \Lambda , \bar{\partial}_b ] = - \ii \partial_b^{\adjoint}$,
		$[ \Lambda , \partial_b ] = \ii \bar{\partial}_b^{\adjoint}$,
		$[ L , \partial_b^{\adjoint} ] = \ii \bar{\partial}_b$,
		$[ L , \bar{\partial}_b^{\adjoint} ] = - \ii \partial_b$.
		\item[{\rm (4)}]
		$\partial_b \bar{\partial}_b^{\adjoint} + \bar{\partial}_b^{\adjoint} \partial_b = 0$,
		$\bar{\partial}_b \partial_b^{\adjoint} + \partial_b^{\adjoint} \bar{\partial}_b = 0$.
		\item[{\rm (5)}]
		Putting $\Delta_{\partial_b} := \partial_b \partial_b^{\adjoint} + \partial_b^{\adjoint} \partial_b$ and
		$\Delta_{\bar{\partial}_b} := \bar{\partial}_b \bar{\partial}_b^{\adjoint} + \bar{\partial}_b^{\adjoint} \bar{\partial}_b$,
		we have $\Delta_{\partial_b} - \Delta_{\bar{\partial}_b} = (k-n) \ii \cL_T$ on $\Omega_H^k (M , E)$.
	\end{enumerate}
\end{proposition}

(3) is the type decomposition of the almost contact Kähler identity $[ \Lambda , d_H ] = - J^{-1} d_H^{\adjoint} J$.
(4) follows from (3) and (1) by the graded Jacobi identity.
(1) is obtained by comparing the type components of the first identity of (\ref{eq:dH-relations}), and (2) by comparing the type components of $[ d_H , L ] = 0$.
(5) follows from (1), (3), and the graded Jacobi identity, as in Kähler geometry.

\section{Adjoint formulas for the Rumin differentials}
\label{sec:adjoint}

From this section on, let $(M , H , J , \theta)$ be a compact Sasakian manifold of dimension $2n+1$, let $E$ be a flat unitary vector bundle on $M$, and abbreviate $\cE^k := \cE^k (M , E)$.
For $0 \leq k \leq n-1$ we often put $m := n - k$.

\begin{definition}
	\label{def:del-E}
	For $0 \leq k \leq n-1$ we put, on $\cE^k$,
	\begin{align*}
		\partial_{\RN} := a_k P \partial_b ,
		\qquad
		\bar{\partial}_{\RN} := a_k P \bar{\partial}_b
		\qquad
		\colon \cE^k \to \cE^{k+1} .
	\end{align*}
	Then $d_{\RN} = a_k P d_H = \partial_{\RN} + \bar{\partial}_{\RN}$.
	Moreover, we define
	$\Delta_{\partial_{\RN}} := \partial_{\RN} \partial_{\RN}^{\adjoint} + \partial_{\RN}^{\adjoint} \partial_{\RN}$ and
	$\Delta_{\bar{\partial}_{\RN}} := \bar{\partial}_{\RN} \bar{\partial}_{\RN}^{\adjoint} + \bar{\partial}_{\RN}^{\adjoint} \bar{\partial}_{\RN}$
	as operators on $\cE^k$ ($0 \leq k \leq n-1$) (on $\cE^0$ we set $\partial_{\RN}^{\adjoint} = \bar{\partial}_{\RN}^{\adjoint} = 0$).
\end{definition}

\begin{proposition}
	\label{prop:projection}
	\begin{enumerate}
		\item[{\rm (1)}]
		$\partial_b^{\adjoint}$ and $\bar{\partial}_b^{\adjoint}$ map primitive forms to primitive forms.
		In particular, on $\cE^{k+1}$ we have $\partial_{\RN}^{\adjoint} = a_k \partial_b^{\adjoint}$ and $\bar{\partial}_{\RN}^{\adjoint} = a_k \bar{\partial}_b^{\adjoint}$ ($0 \leq k \leq n-1$).
		\item[{\rm (2)}]
		Let $0 \leq k \leq n-1$, $\alpha \in \cE^k$, and $m = n-k$. Then
		\begin{align}
			\partial_b \alpha = P \partial_b \alpha + \frac{\ii}{m+1} L \bar{\partial}_b^{\adjoint} \alpha ,
			\qquad
			\bar{\partial}_b \alpha = P \bar{\partial}_b \alpha - \frac{\ii}{m+1} L \partial_b^{\adjoint} \alpha ,
			\label{eq:projection}
		\end{align}
		and $\bar{\partial}_b^{\adjoint} \alpha , \partial_b^{\adjoint} \alpha \in \cE^{k-1}$.
	\end{enumerate}
\end{proposition}

\begin{proof}
	(1) follows from $[ \Lambda , \partial_b^{\adjoint} ] = 0$ etc.\ in \cref{prop:kahler-b} (2).
	For $\psi \in \cE^{k+1}$ and $\alpha \in \cE^k$ we have $( \partial_{\RN} \alpha , \psi ) = a_k ( \partial_b \alpha , \psi ) = a_k ( \alpha , \partial_b^{\adjoint} \psi )$, and since $\partial_b^{\adjoint} \psi$ is primitive, $\partial_{\RN}^{\adjoint} \psi = a_k \partial_b^{\adjoint} \psi$.

	(2)
	By \cref{prop:lefschetz} (3) we can write $\partial_b \alpha = \sum_{r \geq 0} L^r x_r$ with $x_r$ primitive $(k+1-2r)$-forms.
	By \cref{prop:kahler-b} (3), $\Lambda \partial_b \alpha = [ \Lambda , \partial_b ] \alpha = \ii \bar{\partial}_b^{\adjoint} \alpha$, which is primitive by (1).
	On the other hand, by \cref{prop:lefschetz} (2), $\Lambda \partial_b \alpha = \sum_{r \geq 1} r (m + r) L^{r-1} x_r$.
	By the uniqueness of the Lefschetz decomposition we get $x_r = 0$ ($r \geq 2$) and $(m+1) x_1 = \ii \bar{\partial}_b^{\adjoint} \alpha$.
	Since $P \partial_b \alpha = x_0$, we obtain the first formula.
	The second formula is shown similarly.
\end{proof}

\begin{proposition}[\cite{rumin2000subriemannian}*{p.~443, (34)}]
	\label{prop:del-E-square}
	For $0 \leq k \leq n-2$, on $\cE^k$ we have
	$\partial_{\RN}^2 = 0$, $\bar{\partial}_{\RN}^2 = 0$, and $\partial_{\RN} \bar{\partial}_{\RN} + \bar{\partial}_{\RN} \partial_{\RN} = 0$.
\end{proposition}

\begin{proposition}[\cite{rumin2000subriemannian}*{p.~443, (34)}]
	\label{prop:commute-E}
	For $0 \leq k \leq n-1$, on $\cE^k$ we have
	\begin{align*}
		\partial_{\RN} \bar{\partial}_{\RN}^{\adjoint} + \bar{\partial}_{\RN}^{\adjoint} \partial_{\RN} = 0 ,
		\qquad
		\bar{\partial}_{\RN} \partial_{\RN}^{\adjoint} + \partial_{\RN}^{\adjoint} \bar{\partial}_{\RN} = 0 .
	\end{align*}
\end{proposition}

\begin{proposition}[(1) and (2) are \cite{rumin2000subriemannian}*{p.~443, (34)}]
	\label{prop:kahler-rumin}
	For $0 \leq k \leq n-1$, the following hold on $\cE^k$.
	\begin{enumerate}
		\item[{\rm (1)}]
		$d_{\RN} d_{\RN}^{\adjoint} + d_{\RN}^{\adjoint} d_{\RN} = \Delta_{\partial_{\RN}} + \Delta_{\bar{\partial}_{\RN}}$,
		and
		$\Delta_{\RN} = ( \Delta_{\partial_{\RN}} + \Delta_{\bar{\partial}_{\RN}} )^2$.
		\item[{\rm (2)}]
		$\Delta_{\bar{\partial}_{\RN}} - \Delta_{\partial_{\RN}} = \ii \cL_T$.
		\item[{\rm (3)}]
		$\Delta_{\partial_{\RN}}$, $\Delta_{\bar{\partial}_{\RN}}$, and $\cL_T$ commute with each other; $\Delta_{\partial_{\RN}}$ and $\Delta_{\bar{\partial}_{\RN}}$ are formally self-adjoint and nonnegative, and $\cL_T$ is formally skew-adjoint.
	\end{enumerate}
\end{proposition}

The second half of (1) follows from $d_{\RN}^2 = 0$ \cite{rumin1994formes}.
(3) follows from (2) and \cref{prop:LT}.

\begin{proposition}
	\label{prop:intertwine}
	For $0 \leq k \leq n-2$, the operators $\partial_{\RN} , \bar{\partial}_{\RN} \colon \cE^k \to \cE^{k+1}$ and their adjoints $\cE^{k+1} \to \cE^k$ commute with
	$\Delta_{\partial_{\RN}}$, $\Delta_{\bar{\partial}_{\RN}}$, and $\cL_T$.
\end{proposition}

\begin{proof}
	The commutativity with $\cL_T$ follows from \cref{prop:LT}.
	By \cref{prop:del-E-square}, $\partial_{\RN}^2 = 0$ on $\cE^{k-1}$ and $\cE^k$, so
	$\Delta_{\partial_{\RN}} \partial_{\RN} = \partial_{\RN} \partial_{\RN}^{\adjoint} \partial_{\RN} = \partial_{\RN} \Delta_{\partial_{\RN}}$.
	By \cref{prop:kahler-rumin} (2), $\Delta_{\bar{\partial}_{\RN}} = \Delta_{\partial_{\RN}} + \ii \cL_T$, hence $\Delta_{\bar{\partial}_{\RN}} \partial_{\RN} = \partial_{\RN} \Delta_{\bar{\partial}_{\RN}}$.
	The same holds for $\bar{\partial}_{\RN}$, and for the adjoints we take adjoints.
\end{proof}

\section{Eigenvalues and eigenvectors of the Rumin Laplacian}
\label{sec:eigen-rumin}

We write $L_2 (\cE^k)$ for the $L_2$ completion of $\cE^k$.
We first state the following facts, which are used in \cref{sec:torsion}.

\begin{proposition}[\cite{gilkey1984invariance}*{Lemmas 1.6.3, 1.7.4, 1.10.1}]
	\label{prop:heat}
	Let $N$ be a closed manifold of dimension $d$, let $V \to N$ be a Hermitian vector bundle, and let $Q$ be a second-order differential operator acting on $V$ which is formally self-adjoint and nonnegative and whose principal symbol is positive definite for each $\xi \neq 0$.
	Then the following hold.
	\begin{enumerate}
		\item[{\rm (1)}]
		$L_2 (N , V)$ has an orthonormal basis consisting of smooth eigensections of $Q$; each eigenvalue has finite multiplicity, and the eigenvalues accumulate only at $+ \infty$.
		Moreover, for some constant $C$, the number of eigenvalues not exceeding $x$ (counted with multiplicity) is at most $C (1 + x)^{d/2}$.
		The eigensection expansion of a smooth section converges in the $C^{\infty}$ topology (that is, in the $C^k$ norm for every $k$).
		\item[{\rm (2)}]
		$\zeta (Q) (u) := \sum_{\mu > 0} \mu^{-u}$ (where $\mu$ runs over the positive eigenvalues of $Q$ counted with multiplicity) converges absolutely for $\Real u > d/2$ and extends meromorphically to the whole of $\mathbb{C}$.
		Its poles are at most simple and lie in $u \in \{ d/2 - l \mid l = 0, 1, 2, \ldots \} \setminus \{ 0 , -1 , -2 , \ldots \}$.
		In particular, $\zeta (Q)$ is holomorphic at $u = 0$, and if $d$ is odd it is holomorphic at all integers.
	\end{enumerate}
\end{proposition}

The first half of (1) and (2) are due to \cite{gilkey1984invariance}*{Lemmas 1.6.3, 1.10.1} (when $Q$ has a kernel in (2), by the remark after that lemma).
The estimate of the number of eigenvalues in (1) follows from the asymptotic expansion of the heat kernel \cite{gilkey1984invariance}*{Lemma 1.7.4}: for $x \geq 1$, (the number of eigenvalues not exceeding $x$) $\leq e \Tr e^{- Q / x} \leq C x^{d/2}$.
The absolute convergence for $\Real u > d/2$ in (2) also follows from this.
The convergence in the $C^{\infty}$ topology follows from $\| \varphi \|_{C^k} \leq C_k ( 1 + \mu^{j(k)} ) \| \varphi \|_{L_2}$ (\cite{gilkey1984invariance}*{Section 1.6}) and the rapid decay of the expansion coefficients.

Since $\Delta_{\deRham}$ satisfies the assumptions of (2), $\kappa_{\deRham}$ extends meromorphically to the whole of $\mathbb{C}$ and is holomorphic at $s = 0$.

The Rumin Laplacian is not elliptic, but similar facts hold by the Heisenberg calculus.

\begin{proposition}[\cite{rumin1994formes}*{p.~290, p.~300}, \cite{rumin2012analytic}*{Section 3.1, Propositions 10, 11, Remark 12}, \cite{rumin2024topological}*{Theorem 2.6 (theorem numbers refer to arXiv v2)}, \cite{ponge2008heisenberg}*{Theorem 5.1.26, Proposition 6.1.1}, \cite{ponge2007noncommutative}*{Propositions 4.1, 4.2}]
	\label{prop:heat-rumin}
	Let $(M , H)$ be a compact contact manifold of dimension $2n+1$, and let $\Delta$ be $\Delta_{\RN}$ of \cref{def:rumin-laplacian}, or the one with $a_k = 1$ for all $k$ (the Laplacian of Rumin and Seshadri \cite{rumin2012analytic}).
	For $0 \leq k \leq n$, $\Delta |_{\cE^k (M , E)}$ is a differential operator of Heisenberg order $4$ satisfying the Rockland condition, and is maximal hypoelliptic.
	Then the following hold.
	\begin{enumerate}
		\item[{\rm (1)}]
		$L_2 (\cE^k)$ has an orthonormal basis consisting of smooth eigenforms of $\Delta$; each eigenvalue has finite multiplicity, and the eigenvalues accumulate only at $+ \infty$.
		\item[{\rm (2)}]
		As $t \to 0$, the heat kernel has an asymptotic expansion on the diagonal $k_t (x , x) \sim \sum_{j \geq 0} t^{(j-n-1)/2} a_j (x)$,
		where each $a_j$ is a density determined locally by the structure.
		\item[{\rm (3)}]
		$\zeta ( \Delta |_{\cE^k} ) (s)$ (the sum over nonzero eigenvalues) extends meromorphically to the whole of $\mathbb{C}$, is holomorphic at $s = 0$, and
		$\zeta ( \Delta |_{\cE^k} ) (0) = \int_M \tr a_{n+1} - \dim \Ker ( \Delta |_{\cE^k} )$.
		Here $\int_M \tr a_{n+1}$ is the constant term of the asymptotic expansion of $\Tr e^{- t \Delta |_{\cE^k}}$ as $t \to 0$.
	\end{enumerate}
\end{proposition}

The Rockland condition is shown in \cite{rumin1994formes}*{p.~300} for $a_k = 1$ (see \cite{rumin2012analytic}*{Section 3.1}), and in \cite{rumin2024topological}*{Theorem 2.6} (based on \cite{rumin1994formes}*{p.~290}) for the $a_k$ of \cref{def:rumin-laplacian}.
The same holds when twisted by a flat unitary bundle \cite{rumin2012analytic}*{Section 3.1}.
(1) is a consequence of maximal hypoellipticity (see the explanation after Theorem 2.6 of \cite{rumin2024topological}).
(2) is due to \cite{ponge2008heisenberg}*{Theorem 5.1.26} (\cite{rumin2012analytic}*{Proposition 10}).
(3) is due to \cite{ponge2007noncommutative}*{Propositions 4.1, 4.2 (3)} (\cite{rumin2012analytic}*{Proposition 11}).
Since \cite{rumin2012analytic} defines the zeta function including the eigenvalue $0$, $\zeta (0)$ there is exactly the local term (Remark 12 of that paper).
Hence $\kappa_{\RN}$ also extends meromorphically to the whole of $\mathbb{C}$ and is holomorphic at $s = 0$.

\subsection{The case \texorpdfstring{$k < n$}{k < n}}
\label{subsec:eigen-rumin-k-less-n}

For $0 \leq j \leq n-1$ and a positive real number $c$, we consider the operator on $\cE^j$
\begin{align}
	P_c := - \cL_T^2 + c \, ( \Delta_{\partial_{\RN}} + \Delta_{\bar{\partial}_{\RN}} ) .
	\label{eq:def-P}
\end{align}
By \cref{prop:kahler-rumin}, $P_c$ is a formally self-adjoint nonnegative second-order differential operator, and it commutes with $\Delta_{\partial_{\RN}}$, $\Delta_{\bar{\partial}_{\RN}}$, and $\cL_T$.

\begin{proposition}
	\label{prop:symbol}
	Let $0 \leq j \leq n-1$, $x \in M$, and $\xi \in H_x^* \setminus \{ 0 \}$.
	Define $\sigma_j (\xi) \colon {\bwedge}_{\prim}^j \to {\bwedge}_{\prim}^{j+1}$ by $\sigma_j (\xi) \alpha := P ( \xi \wedge \alpha )$ ($\sigma_{-1} := 0$).
	Then $\Ker \sigma_j (\xi) = \Ima \sigma_{j-1} (\xi)$.
	Consequently, for any positive numbers $a$ and $b$,
	$a \, \sigma_j (\xi)^{\adjoint} \sigma_j (\xi) + b \, \sigma_{j-1} (\xi) \sigma_{j-1} (\xi)^{\adjoint}$
	is positive definite on ${\bwedge}_{\prim}^j$.
\end{proposition}

\begin{proof}
	First we show $\sigma_j (\xi) \sigma_{j-1} (\xi) = 0$.
	For $\delta \in {\bwedge}_{\prim}^{j-1}$ we can write $\xi \wedge \delta = P ( \xi \wedge \delta ) + L \gamma$, so
	$\xi \wedge P ( \xi \wedge \delta ) = - \xi \wedge L \gamma = - L ( \xi \wedge \gamma )$, which becomes $0$ after applying $P$.

	Next, suppose $\alpha \in {\bwedge}_{\prim}^j$ satisfies $P ( \xi \wedge \alpha ) = 0$.
	By \cref{prop:lefschetz} (3) we can write $\xi \wedge \alpha = L \beta$ ($\beta \in {\bwedge}^{j-1}$).
	Then $L ( \xi \wedge \beta ) = \xi \wedge \xi \wedge \alpha = 0$, and since $\xi \wedge \beta$ is a $j$-form with $j \leq n-1$, we get $\xi \wedge \beta = 0$ by \cref{prop:lefschetz} (4).
	Since $\xi \neq 0$, we can write $\beta = \xi \wedge \gamma$ ($\gamma \in {\bwedge}^{j-2}$).
	Then $\xi \wedge ( \alpha - L \gamma ) = 0$, so we can write $\alpha - L \gamma = \xi \wedge \delta$ ($\delta \in {\bwedge}^{j-1}$).
	Applying $P$ gives $\alpha = P ( \xi \wedge \delta ) = P ( \xi \wedge P \delta )$ (since $\delta - P \delta \in L {\bwedge}^{j-3}$ and $\xi \wedge$ preserves the image of $L$).
	Hence $\alpha \in \Ima \sigma_{j-1} (\xi)$.

	We show the second half.
	If $\alpha$ lies in the kernel of the operator in question, then $\sigma_j (\xi) \alpha = 0$ and $\sigma_{j-1} (\xi)^{\adjoint} \alpha = 0$.
	By the first half, $\alpha \in \Ima \sigma_{j-1} (\xi)$, and since $\alpha$ is orthogonal to $\Ima \sigma_{j-1} (\xi)$, we get $\alpha = 0$.
\end{proof}

\begin{proposition}
	\label{prop:elliptic}
	For $0 \leq j \leq n-1$ and $c > 0$, $P_c$ is a second-order elliptic differential operator on $\cE^j$, and its principal symbol is positive definite for each $\xi \neq 0$.
\end{proposition}

\begin{proof}
	Decompose a cotangent vector as $\xi = \xi_H + \xi_T \theta$ ($\xi_H \in H^*$).
	Since $d_{\RN} = a_j P \circ d$ on $\cE^j$ and $P ( \theta \wedge - ) = 0$, the principal symbol of $d_{\RN}$ is $\ii a_j \sigma_j (\xi_H)$.
	The principal symbol of $- \cL_T^2$ is $\xi_T^2$.
	Hence, by \cref{prop:kahler-rumin} (1), the principal symbol of $P_c = - \cL_T^2 + c \, ( d_{\RN} d_{\RN}^{\adjoint} + d_{\RN}^{\adjoint} d_{\RN} )$ is
	\begin{align*}
		\sigma (P_c) (\xi)
		=
			\xi_T^2
			+ c \, \bigl( a_j^2 \sigma_j (\xi_H)^{\adjoint} \sigma_j (\xi_H) + a_{j-1}^2 \sigma_{j-1} (\xi_H) \sigma_{j-1} (\xi_H)^{\adjoint} \bigr) .
	\end{align*}
	The second term on the right-hand side is nonnegative.
	If $\xi_T \neq 0$, the first term $\xi_T^2$ is positive, so $\sigma (P_c) (\xi)$ is positive definite.
	If $\xi_T = 0$, then $\xi_H = \xi \neq 0$, and the second term is positive definite by \cref{prop:symbol}, so $\sigma (P_c) (\xi)$ is positive definite.
\end{proof}

\begin{definition}
	\label{def:F}
	For $0 \leq k \leq n-1$ and $\lambda_{10} , \lambda_{01} \geq 0$ we put
	\begin{align*}
		\cF^k (\lambda_{10} , \lambda_{01})
		& := \{ \phi \in \cE^k \mid \Delta_{\partial_{\RN}} \phi = \lambda_{10} \phi , \ \Delta_{\bar{\partial}_{\RN}} \phi = \lambda_{01} \phi \} ,
		\\
		\cG^k (\lambda_{10} , \lambda_{01})
		& := \cF^k (\lambda_{10} , \lambda_{01}) \cap \Ker \partial_{\RN}^{\adjoint} \cap \Ker \bar{\partial}_{\RN}^{\adjoint}
	\end{align*}
	(we allow the case $\cF^k (\lambda_{10} , \lambda_{01}) = \cG^k (\lambda_{10} , \lambda_{01}) = 0$).
	By \cref{prop:kahler-rumin} (2), on $\cF^k (\lambda_{10} , \lambda_{01})$ we have
	\begin{align}
		\cL_T = \ii \lambda_T ,
		\qquad
		\lambda_T := \lambda_{10} - \lambda_{01} .
		\label{eq:lambda-T}
	\end{align}
\end{definition}

\begin{proposition}
	\label{prop:joint-eigen}
	For $0 \leq k \leq n-1$, each $\cF^k (\lambda_{10} , \lambda_{01})$ is finite dimensional, and
	$L_2 (\cE^k)$ is the Hilbert direct sum of the $\cF^k (\lambda_{10} , \lambda_{01})$ ($(\lambda_{10} , \lambda_{01}) \in [0 , \infty)^2$).
	On $\cF^k (\lambda_{10} , \lambda_{01})$, $P_c$ acts as multiplication by $\lambda_T^2 + c ( \lambda_{10} + \lambda_{01} )$.
\end{proposition}

\begin{proof}
	By \cref{prop:elliptic} and \cref{prop:heat} (1), each eigenspace of $P_1$ is a finite-dimensional space of smooth sections, and $L_2 (\cE^k)$ is their Hilbert direct sum.
	Since $\Delta_{\partial_{\RN}}$ and $\Delta_{\bar{\partial}_{\RN}}$ commute with $P_1$ and are formally self-adjoint, they preserve each eigenspace of $P_1$ and are commuting self-adjoint operators there.
	Hence they can be diagonalized simultaneously, and we obtain the assertion.
	The last assertion follows from (\ref{eq:lambda-T}).
\end{proof}

\begin{proposition}
	\label{prop:F-structure}
	Let $0 \leq k \leq n-1$, fix $\lambda_{10} , \lambda_{01} \geq 0$, and write $\cF^j := \cF^j (\lambda_{10} , \lambda_{01})$ and $\cG^j := \cG^j (\lambda_{10} , \lambda_{01})$ (set to be $0$ for $j < 0$).
	\begin{enumerate}
		\item[{\rm (1)}]
		For $\phi , \phi' \in \cG^{k-1}$ and $\chi , \chi' \in \cG^{k-2}$,
		\begin{align*}
			( \partial_{\RN} \phi , \partial_{\RN} \phi' ) & = \lambda_{10} ( \phi , \phi' ) ,
			\\
			( \bar{\partial}_{\RN} \phi , \bar{\partial}_{\RN} \phi' ) & = \lambda_{01} ( \phi , \phi' ) ,
			\\
			( \partial_{\RN} \bar{\partial}_{\RN} \chi , \partial_{\RN} \bar{\partial}_{\RN} \chi' ) & = \lambda_{10} \lambda_{01} ( \chi , \chi' ) .
		\end{align*}
		\item[{\rm (2)}]
		There is an orthogonal decomposition
		\begin{align*}
			\cF^k
			= \cG^k
			\oplus \partial_{\RN} \cG^{k-1}
			\oplus \bar{\partial}_{\RN} \cG^{k-1}
			\oplus \partial_{\RN} \bar{\partial}_{\RN} \cG^{k-2} .
		\end{align*}
	\end{enumerate}
\end{proposition}

\begin{proof}
	By \cref{prop:intertwine}, $\partial_{\RN}$ and $\bar{\partial}_{\RN}$ map $\cF^{j}$ to $\cF^{j+1}$, and their adjoints map $\cF^{j+1}$ to $\cF^{j}$ ($j + 1 \leq n-1$).
	We use \cref{prop:commute-E}.

	(1)
	Since $\partial_{\RN}^{\adjoint} \phi' = 0$, we have $( \partial_{\RN} \phi , \partial_{\RN} \phi' ) = ( \phi , \Delta_{\partial_{\RN}} \phi' ) = \lambda_{10} ( \phi , \phi' )$.
	The second formula is similar.
	For the third, by $\partial_{\RN}^{\adjoint} \bar{\partial}_{\RN} \chi' = - \bar{\partial}_{\RN} \partial_{\RN}^{\adjoint} \chi' = 0$,
	$( \partial_{\RN} \bar{\partial}_{\RN} \chi , \partial_{\RN} \bar{\partial}_{\RN} \chi' ) = ( \bar{\partial}_{\RN} \chi , \Delta_{\partial_{\RN}} \bar{\partial}_{\RN} \chi' ) = \lambda_{10} \lambda_{01} ( \chi , \chi' )$.

	(2)
	We show orthogonality.
	Since $\cG^k$ is contained in $\Ker \partial_{\RN}^{\adjoint} \cap \Ker \bar{\partial}_{\RN}^{\adjoint}$, it is orthogonal to the other three (which are contained in $\Ima \partial_{\RN} + \Ima \bar{\partial}_{\RN}$).
	For $\phi , \phi' \in \cG^{k-1}$ we have $( \partial_{\RN} \phi , \bar{\partial}_{\RN} \phi' ) = ( \phi , \partial_{\RN}^{\adjoint} \bar{\partial}_{\RN} \phi' ) = - ( \phi , \bar{\partial}_{\RN} \partial_{\RN}^{\adjoint} \phi' ) = 0$.
	For $\chi \in \cG^{k-2}$,
	$( \partial_{\RN} \phi , \partial_{\RN} \bar{\partial}_{\RN} \chi ) = ( \phi , \partial_{\RN}^{\adjoint} \partial_{\RN} \bar{\partial}_{\RN} \chi ) = \lambda_{10} ( \phi , \bar{\partial}_{\RN} \chi ) = \lambda_{10} ( \bar{\partial}_{\RN}^{\adjoint} \phi , \chi ) = 0$
	(we used $\partial_{\RN}^{\adjoint} \bar{\partial}_{\RN} \chi = 0$).
	By \cref{prop:del-E-square}, $\partial_{\RN} \bar{\partial}_{\RN} \chi = - \bar{\partial}_{\RN} \partial_{\RN} \chi$, so similarly $( \bar{\partial}_{\RN} \phi , \partial_{\RN} \bar{\partial}_{\RN} \chi ) = 0$.

	We show by induction on $k$ that the right-hand side is the whole of $\cF^k$.
	For $k = 0$ we have $\cF^0 = \cG^0$ (since $\partial_{\RN}^{\adjoint} = \bar{\partial}_{\RN}^{\adjoint} = 0$ on $\cE^0$).
	Let $k \geq 1$ and suppose the assertion holds for $\cF^{k-1}$.
	By \cref{prop:del-E-square},
	\begin{align*}
		\partial_{\RN} \cF^{k-1} + \bar{\partial}_{\RN} \cF^{k-1}
		= \partial_{\RN} \cG^{k-1} + \bar{\partial}_{\RN} \cG^{k-1} + \partial_{\RN} \bar{\partial}_{\RN} \cG^{k-2}
	\end{align*}
	(by $\partial_{\RN} \partial_{\RN} = 0$, $\partial_{\RN} \partial_{\RN} \bar{\partial}_{\RN} = 0$, $\bar{\partial}_{\RN} \partial_{\RN} \bar{\partial}_{\RN} = - \partial_{\RN} \bar{\partial}_{\RN} \bar{\partial}_{\RN} = 0$, etc.).
	Suppose $u \in \cF^k$ is orthogonal to this space.
	Since $\partial_{\RN}^{\adjoint} u \in \cF^{k-1}$ and $( \partial_{\RN}^{\adjoint} u , v ) = ( u , \partial_{\RN} v ) = 0$ for all $v \in \cF^{k-1}$, we get $\partial_{\RN}^{\adjoint} u = 0$.
	Similarly $\bar{\partial}_{\RN}^{\adjoint} u = 0$, so $u \in \cG^k$.
	Since $\cF^k$ is finite dimensional, we obtain the assertion.
\end{proof}

\begin{definition}
	\label{def:generators}
	For $0 \leq k \leq n-1$, take an orthonormal basis of each $\cG^k (\lambda_{10} , \lambda_{01})$, and let $\mathfrak{G}_k$ be the union of all of them.
	We call $\phi \in \mathfrak{G}_k$ a generator of $\cE^k$, and write its eigenvalues as $\lambda_{10} (\phi)$, $\lambda_{01} (\phi)$, and $\lambda_T (\phi) = \lambda_{10} (\phi) - \lambda_{01} (\phi)$.
	We classify the generators $\phi$ as follows.
	\begin{itemize}
		\item
		Type (H): $\lambda_{10} = \lambda_{01} = 0$.
		\item
		Type (C): $\lambda_{10} > 0 = \lambda_{01}$ or $\lambda_{01} > 0 = \lambda_{10}$.
		\item
		Type (D): $\lambda_{10} > 0$ and $\lambda_{01} > 0$.
	\end{itemize}
\end{definition}

\begin{corollary}
	\label{cor:basis-low}
	For $0 \leq k \leq n-1$, the following set is an orthonormal basis of $L_2 (\cE^k)$:
	\begin{align*}
		\mathfrak{G}_k
		& \cup \{ \lambda_{10} (\phi)^{-1/2} \partial_{\RN} \phi \mid \phi \in \mathfrak{G}_{k-1} , \ \lambda_{10} (\phi) > 0 \}
		\\
		& \cup \{ \lambda_{01} (\phi)^{-1/2} \bar{\partial}_{\RN} \phi \mid \phi \in \mathfrak{G}_{k-1} , \ \lambda_{01} (\phi) > 0 \}
		\\
		& \cup \{ ( \lambda_{10} (\chi) \lambda_{01} (\chi) )^{-1/2} \partial_{\RN} \bar{\partial}_{\RN} \chi \mid \chi \in \mathfrak{G}_{k-2} \text{ of type (D)} \}
		.
	\end{align*}
	Each element is a joint eigenform of $\Delta_{\partial_{\RN}}$, $\Delta_{\bar{\partial}_{\RN}}$, and $\cL_T$, with eigenvalues equal to $\lambda_{10}$, $\lambda_{01}$, and $\ii \lambda_T$ of the original generator.
	The generators of type (H) form an orthonormal basis of $\Ker \Delta_{\RN} \cap \cE^k$, and on the other basis elements $\Delta_{\RN} = ( \lambda_{10} + \lambda_{01} )^2 > 0$.
\end{corollary}

\begin{proof}
	This follows from \cref{prop:joint-eigen,prop:F-structure}.
	The assertion on the eigenvalues follows from \cref{prop:intertwine}.
	The last assertion follows since $\Delta_{\RN} = ( \lambda_{10} + \lambda_{01} )^2$ on $\cF^k (\lambda_{10} , \lambda_{01})$ by \cref{prop:kahler-rumin} (1).
\end{proof}

We summarize the properties of generators.

\begin{proposition}
	\label{prop:generator}
	Let $0 \leq k \leq n-1$ and $\phi \in \mathfrak{G}_k$, and write $m = n-k$, $\lambda_{10} = \lambda_{10} (\phi)$, $\lambda_{01} = \lambda_{01} (\phi)$, and $\lambda_T = \lambda_{10} - \lambda_{01}$.
	Put
	\begin{align*}
		A := \partial_b \phi ,
		\qquad
		B := \bar{\partial}_b \phi ,
		\qquad
		C := \partial_b \bar{\partial}_b \phi - \ii \lambda_{01} L \phi .
	\end{align*}
	Then the following hold.
	\begin{enumerate}
		\item[{\rm (1)}]
		$\partial_b^{\adjoint} \phi = \bar{\partial}_b^{\adjoint} \phi = 0$ and $\cL_T \phi = \ii \lambda_T \phi$, and $A$, $B$, $C$ are primitive.
		Moreover $\partial_{\RN} \phi = a_k A$ and $\bar{\partial}_{\RN} \phi = a_k B$, and for $k \leq n-2$, $\partial_{\RN} \bar{\partial}_{\RN} \phi = a_k a_{k+1} C$.
		\item[{\rm (2)}]
		\begin{align*}
			d_H \phi & = A + B ,
			&
			d_H A & = - C - \ii \lambda_{10} L \phi ,
			\\
			d_H B & = C + \ii \lambda_{01} L \phi ,
			&
			d_H C & = - \ii \lambda_{01} L A - \ii \lambda_{10} L B .
		\end{align*}
		More precisely, $\partial_b A = 0$, $\bar{\partial}_b A = - C - \ii \lambda_{10} L \phi$, $\partial_b B = C + \ii \lambda_{01} L \phi$, $\bar{\partial}_b B = 0$, $\partial_b C = - \ii \lambda_{01} L A$, and $\bar{\partial}_b C = - \ii \lambda_{10} L B$.
		\item[{\rm (3)}]
		\begin{align*}
			\partial_b^{\adjoint} A & = m \lambda_{10} \phi ,
			&
			\bar{\partial}_b^{\adjoint} A & = 0 ,
			\\
			\partial_b^{\adjoint} B & = 0 ,
			&
			\bar{\partial}_b^{\adjoint} B & = m \lambda_{01} \phi ,
			\\
			\partial_b^{\adjoint} C & = (m-1) \lambda_{10} B ,
			&
			\bar{\partial}_b^{\adjoint} C & = - (m-1) \lambda_{01} A .
		\end{align*}
		\item[{\rm (4)}]
		If $\| \phi \| = 1$, then $\| A \|^2 = m \lambda_{10}$, $\| B \|^2 = m \lambda_{01}$, $\| C \|^2 = m (m-1) \lambda_{10} \lambda_{01}$, and $( A , B ) = 0$.
		In particular, $A = C = 0$ if $\lambda_{10} = 0$, $B = C = 0$ if $\lambda_{01} = 0$, and $C = 0$ if $m = 1$.
	\end{enumerate}
\end{proposition}

\begin{proof}
	(1)
	By \cref{prop:projection} (1), $\partial_{\RN}^{\adjoint} \phi = a_{k-1} \partial_b^{\adjoint} \phi$, so $\partial_b^{\adjoint} \phi = 0$, and similarly $\bar{\partial}_b^{\adjoint} \phi = 0$ (trivial for $k = 0$).
	$\cL_T \phi = \ii \lambda_T \phi$ is (\ref{eq:lambda-T}).
	By (\ref{eq:projection}), $A = P \partial_b \phi$ and $B = P \bar{\partial}_b \phi$ are primitive.
	By \cref{prop:kahler-b} (3), $\Lambda B = - \ii \partial_b^{\adjoint} \phi = 0$, and
	\begin{align*}
		\Lambda \partial_b \bar{\partial}_b \phi = [ \Lambda , \partial_b ] B + \partial_b \Lambda B = \ii \bar{\partial}_b^{\adjoint} \bar{\partial}_b \phi .
	\end{align*}
	By \cref{prop:projection} (1), $\Delta_{\bar{\partial}_{\RN}} \phi = \bar{\partial}_{\RN}^{\adjoint} \bar{\partial}_{\RN} \phi = a_k^2 \bar{\partial}_b^{\adjoint} \bar{\partial}_b \phi$, so $\bar{\partial}_b^{\adjoint} B = \bar{\partial}_b^{\adjoint} \bar{\partial}_b \phi = m \lambda_{01} \phi$ and $\Lambda \partial_b \bar{\partial}_b \phi = \ii m \lambda_{01} \phi$.
	As in the proof of \cref{prop:projection} (2), we can write $\partial_b \bar{\partial}_b \phi = x_0 + L x_1$ ($x_0$ primitive, $x_1$ a primitive $k$-form), and since $\Lambda L x_1 = m x_1$ we get $x_1 = \ii \lambda_{01} \phi$, that is, $C = x_0$ is primitive.
	For $k \leq n-2$, applying $\partial_{\RN} = a_{k+1} P \partial_b$ to $\bar{\partial}_{\RN} \phi = a_k B$ gives $\partial_{\RN} \bar{\partial}_{\RN} \phi = a_k a_{k+1} P \partial_b \bar{\partial}_b \phi = a_k a_{k+1} C$.

	(2)
	By \cref{prop:kahler-b} (1), $\partial_b A = \partial_b^2 \phi = 0$, $\bar{\partial}_b B = 0$,
	$\bar{\partial}_b A = - \partial_b \bar{\partial}_b \phi - L \cL_T \phi = - C - \ii \lambda_{01} L \phi - \ii \lambda_T L \phi = - C - \ii \lambda_{10} L \phi$, and
	$\partial_b B = C + \ii \lambda_{01} L \phi$.
	Also $\partial_b C = - \ii \lambda_{01} L \partial_b \phi = - \ii \lambda_{01} L A$, and since $\cL_T$ commutes with $\bar{\partial}_b$,
	$\bar{\partial}_b C = \bar{\partial}_b \partial_b B - \ii \lambda_{01} L B = - \partial_b \bar{\partial}_b B - L \cL_T B - \ii \lambda_{01} L B = - \ii ( \lambda_T + \lambda_{01} ) L B = - \ii \lambda_{10} L B$.

	(3)
	$\partial_b^{\adjoint} A = \partial_b^{\adjoint} \partial_b \phi = m \lambda_{10} \phi$ is shown as in (1).
	By \cref{prop:kahler-b} (4), $\bar{\partial}_b^{\adjoint} A = - \partial_b \bar{\partial}_b^{\adjoint} \phi = 0$ and $\partial_b^{\adjoint} B = 0$, and $\bar{\partial}_b^{\adjoint} B = m \lambda_{01} \phi$ was shown in (1).
	By \cref{prop:kahler-b} (3), $\partial_b^{\adjoint} L \phi = L \partial_b^{\adjoint} \phi - [ L , \partial_b^{\adjoint} ] \phi = - \ii B$, and similarly $\bar{\partial}_b^{\adjoint} L \phi = \ii A$.
	Hence, by (2) and \cref{prop:kahler-b} (4),
	\begin{align*}
		\partial_b^{\adjoint} C
		& = \partial_b^{\adjoint} \partial_b B - \ii \lambda_{01} \partial_b^{\adjoint} L \phi
		= \partial_b^{\adjoint} ( - \bar{\partial}_b A - \ii \lambda_T L \phi ) - \lambda_{01} B
		\\
		& = \bar{\partial}_b \partial_b^{\adjoint} A - \lambda_T B - \lambda_{01} B
		= ( m \lambda_{10} - \lambda_{10} ) B ,
		\\
		\bar{\partial}_b^{\adjoint} C
		& = \bar{\partial}_b^{\adjoint} \partial_b B - \ii \lambda_{01} \bar{\partial}_b^{\adjoint} L \phi
		= - \partial_b \bar{\partial}_b^{\adjoint} B + \lambda_{01} A
		= - ( m - 1 ) \lambda_{01} A
	\end{align*}
	(we used $\partial_b B = - \bar{\partial}_b A - L \cL_T \phi$).

	(4)
	$\| A \|^2 = ( \partial_b^{\adjoint} A , \phi ) = m \lambda_{10}$, $\| B \|^2 = m \lambda_{01}$, and $( A , B ) = ( \bar{\partial}_b^{\adjoint} A , \phi ) = 0$.
	Since $C$ is primitive and pointwise orthogonal to $L \phi$, $\| C \|^2 = ( C , \partial_b B ) = ( \partial_b^{\adjoint} C , B ) = (m-1) \lambda_{10} \| B \|^2 = m (m-1) \lambda_{10} \lambda_{01}$.
	The last assertion follows from these.
\end{proof}

\subsection{The case \texorpdfstring{$k = n$}{k = n}}
\label{subsec:eigen-rumin-k-eq-n}

We consider the operators $\partial_{\RN} = a_{n-1} P \partial_b$ and $\bar{\partial}_{\RN} = a_{n-1} P \bar{\partial}_b$ from $\cE^{n-1}$ to $\cE^n$ ($a_{n-1} = 1$).
Put
\begin{align*}
	\cK := \{ \omega \in L_2 (\cE^n) \mid ( \omega , \partial_{\RN} \psi ) = ( \omega , \bar{\partial}_{\RN} \psi ) = 0 \ \text{(for all $\psi \in \cE^{n-1}$)} \} ,
\end{align*}
and let $\cK_{\infty} := \cK \cap \cE^n$.
For $\omega \in \cE^n$, $\omega \in \cK_{\infty}$ is equivalent to $\partial_b^{\adjoint} \omega = \bar{\partial}_b^{\adjoint} \omega = 0$ (\cref{prop:projection} (1)).

\begin{proposition}
	\label{prop:basis-middle}
	The following set is an orthonormal basis of $\cK^{\perp} \subset L_2 (\cE^n)$:
	\begin{align*}
		& \phantom{{}\cup{}} \{ \lambda_{10} (\phi)^{-1/2} \partial_{\RN} \phi \mid \phi \in \mathfrak{G}_{n-1} , \ \lambda_{10} (\phi) > 0 \}
		\\
		& \cup \{ \lambda_{01} (\phi)^{-1/2} \bar{\partial}_{\RN} \phi \mid \phi \in \mathfrak{G}_{n-1} , \ \lambda_{01} (\phi) > 0 \}
		\\
		& \cup \{ ( \lambda_{10} (\chi) \lambda_{01} (\chi) )^{-1/2} \partial_{\RN} \bar{\partial}_{\RN} \chi \mid \chi \in \mathfrak{G}_{n-2} \text{ of type (D)} \}
		.
	\end{align*}
\end{proposition}

\begin{proof}
	Let $\{ \psi_i \}$ be the basis of \cref{cor:basis-low}; then the expansion $\psi = \sum_i c_i \psi_i$ of $\psi \in \cE^{n-1}$ converges in the $C^{\infty}$ topology (\cref{prop:heat} (1), \cref{prop:elliptic}).
	Hence $\cK^{\perp}$ is the closure of the span of $\partial_{\RN} \psi_i$ and $\bar{\partial}_{\RN} \psi_i$.
	By \cref{prop:del-E-square} ($\partial_{\RN}^2 = \bar{\partial}_{\RN}^2 = 0$ and $\partial_{\RN} \bar{\partial}_{\RN} = - \bar{\partial}_{\RN} \partial_{\RN}$ on $\cE^{n-2}$), and since generators of type (H), as well as generators of type (C) for one of the two operators, lie in $\Ker \partial_{\RN}$ or $\Ker \bar{\partial}_{\RN}$ (if $\Delta_{\partial_{\RN}} \phi = 0$ then $\partial_{\RN} \phi = 0$), these elements are constant multiples of elements of the above set, or $0$.
	The orthonormality is shown by the same computation as in the proof of \cref{prop:F-structure} (1), (2).
	Indeed, that computation used only \cref{prop:commute-E} on $\cE^{n-1}$, \cref{prop:del-E-square} (on $\cE^{n-2}$), and the eigenvalues of $\Delta_{\partial_{\RN}}$ and $\Delta_{\bar{\partial}_{\RN}}$ on $\cE^{n-1}$.
	The orthogonality of elements coming from different $(\lambda_{10} , \lambda_{01})$ follows, for example, from $( \partial_{\RN} \phi , \partial_{\RN} \phi' ) = ( \phi , \Delta_{\partial_{\RN}} \phi' )$ and the orthogonality between the $\cF^{n-1}$'s.
\end{proof}

That $\cK$ has an orthonormal basis consisting of smooth eigenforms of $\cL_T$ will be shown in \cref{sec:eigen-comparison} using the Hodge-de Rham Laplacian (\cref{prop:K-basis}).
Here we state properties of the elements of $\cK_{\infty}$.

\begin{proposition}
	\label{prop:K}
	Let $\omega \in \cK_{\infty}$.
	Then $d_H \omega = 0$, $L \omega = 0$, $d \omega = \theta \wedge \cL_T \omega$, $d^{\adjoint} \omega = 0$, $d ( \theta \wedge \omega ) = 0$, and $d^{\adjoint} ( \theta \wedge \omega ) = - \cL_T \omega$.
	Moreover, $D \omega = \theta \wedge \cL_T \omega$, and $\cL_T \omega \in \cK_{\infty}$.
\end{proposition}

\begin{proof}
	By \cref{prop:kahler-b} (3), $\Lambda d_H \omega = [ \Lambda , d_H ] \omega = \ii ( \bar{\partial}_b^{\adjoint} - \partial_b^{\adjoint} ) \omega = 0$, and since $\Lambda$ is injective on ${\bwedge}^{n+1} H^*$ by \cref{prop:lefschetz} (4), we get $d_H \omega = 0$.
	$L \omega = 0$ follows from \cref{prop:lefschetz} (4).
	The remaining identities follow from (\ref{eq:d-matrix}), (\ref{eq:d-adjoint-matrix}), $\Lambda \omega = 0$, and $d_H^{\adjoint} \omega = ( \partial_b^{\adjoint} + \bar{\partial}_b^{\adjoint} ) \omega = 0$.
	The formula for $D \omega$ follows from (\ref{eq:D}) and $d_H \omega = 0$.
	$\cL_T \omega \in \cK_{\infty}$ follows from \cref{prop:LT}.
\end{proof}

\section{Eigenvalues of the Hodge-de Rham Laplacian and the Rumin Laplacian}
\label{sec:eigen-comparison}

\subsection{Decomposition into multiplets}
\label{subsec:multiplet}

\begin{definition}
	\label{def:multiplet}
	Let $0 \leq k \leq n-1$ and $\phi \in \mathfrak{G}_k$, and let $A$, $B$, $C$ be as in \cref{prop:generator}.
	Let $S (\phi)$ be the set of nonzero elements among $\{ \phi , A , B , C \}$, and put
	\begin{align*}
		V_H (\phi) := \operatorname{span} \{ L^r \psi \mid \psi \in S (\phi) , \ r \geq 0 \} ,
		\qquad
		V (\phi) := V_H (\phi) \oplus \theta \wedge V_H (\phi) .
	\end{align*}
	We call $V (\phi)$ the multiplet generated by $\phi$.
\end{definition}

\begin{proposition}
	\label{prop:multiplet-invariant}
	Let $0 \leq k \leq n-1$ and $\phi \in \mathfrak{G}_k$.
	\begin{enumerate}
		\item[{\rm (1)}]
		$V (\phi)$ is a finite-dimensional space of smooth forms.
		Write $\deg \psi$ for the degree (as a differential form) of $\psi \in S (\phi)$ ($\deg \phi = k$, $\deg A = \deg B = k+1$, $\deg C = k+2$).
		Then
		\begin{align*}
			\{ L^r \psi , \ \theta \wedge L^r \psi \mid \psi \in S (\phi) , \ 0 \leq r \leq n - \deg \psi \}
		\end{align*}
		is an orthogonal basis of $V (\phi)$ (none of its elements is $0$).
		\item[{\rm (2)}]
		$V_H (\phi)$ is preserved by $\partial_b$, $\bar{\partial}_b$, $\partial_b^{\adjoint}$, $\bar{\partial}_b^{\adjoint}$, $L$, $\Lambda$, and $\cL_T$, and $\cL_T = \ii \lambda_T$ on $V_H (\phi)$.
		\item[{\rm (3)}]
		$V (\phi)$ is preserved by $d$, $d^{\adjoint}$, and $\Delta_{\deRham}$.
		\item[{\rm (4)}]
		If $\phi \neq \phi'$, then $V (\phi)$ and $V (\phi')$ are orthogonal with respect to the $L_2$ inner product.
	\end{enumerate}
\end{proposition}

\begin{proof}
	By \cref{prop:generator} (1), (4), each element of $S (\phi)$ is a nonzero constant multiple of an element of the orthonormal basis of \cref{cor:basis-low} or \cref{prop:basis-middle}.
	Indeed, $\phi$ is itself such an element, $A = a_k^{-1} \partial_{\RN} \phi$ and $B = a_k^{-1} \bar{\partial}_{\RN} \phi$, and if $C \neq 0$ then $\phi$ is of type (D) with $m \geq 2$, so $C = (a_k a_{k+1})^{-1} \partial_{\RN} \bar{\partial}_{\RN} \phi$.
	Moreover, for distinct generators $\phi \neq \phi'$, the elements of $S (\phi)$ and those of $S (\phi')$ are constant multiples of distinct elements of these orthonormal bases.

	(1)
	If $\psi , \psi' \in \cE^j$ are orthogonal with respect to the $L_2$ inner product, then $L^r \psi$ and $L^r \psi'$ are also orthogonal by (\ref{eq:norm-Lr}).
	If the degrees $\deg \psi$ or the exponents $r$ differ, then $L^r \psi$ and $L^{r'} \psi'$ are pointwise orthogonal by \cref{prop:lefschetz} (3).
	Horizontal forms and $\theta \wedge$(horizontal forms) are pointwise orthogonal.
	$L^r \psi \neq 0 \iff r \leq n - \deg \psi$ follows from \cref{prop:lefschetz} (2).

	(2)
	By \cref{prop:kahler-b} (2), $\partial_b L^r \psi = L^r \partial_b \psi$, and by \cref{prop:generator} (2), $\partial_b \psi \in V_H (\phi)$.
	By \cref{prop:kahler-b} (3), $[ \partial_b^{\adjoint} , L ] = - \ii \bar{\partial}_b$, and since $\bar{\partial}_b$ commutes with $L$,
	$\partial_b^{\adjoint} L^r \psi = L^r \partial_b^{\adjoint} \psi - \ii r L^{r-1} \bar{\partial}_b \psi$.
	By \cref{prop:generator} (2), (3), this belongs to $V_H (\phi)$.
	The same holds for $\bar{\partial}_b$ and $\bar{\partial}_b^{\adjoint}$, and for $\Lambda$ it follows from \cref{prop:lefschetz} (2).
	Since $\cL_T$ commutes with $\partial_b$, $\bar{\partial}_b$, and $L$, and $\cL_T \phi = \ii \lambda_T \phi$, we have $\cL_T = \ii \lambda_T$ on $V_H (\phi)$.

	(3)
	Since $d_H = \partial_b + \bar{\partial}_b$ and $d_H^{\adjoint} = \partial_b^{\adjoint} + \bar{\partial}_b^{\adjoint}$, this follows from (2), (\ref{eq:d-matrix}), and (\ref{eq:d-adjoint-matrix}).

	(4)
	The same as the proof of (1).
\end{proof}

\begin{proposition}
	\label{prop:completeness}
	Put $\cW := \cK \oplus \theta \wedge \cK$.
	The space $L_2 \Omega^{\bullet} (M , E)$ of $L_2$ differential forms is the Hilbert direct sum of the $V (\phi)$ ($\phi \in \mathfrak{G}_0 \cup \cdots \cup \mathfrak{G}_{n-1}$) and $\cW$.
\end{proposition}

\begin{proof}
	By (\ref{eq:horizontal-vertical}) and \cref{prop:lefschetz} (2), (3), $L_2 \Omega^q (M , E)$ is the orthogonal direct sum of
	$L^r L_2 (\cE^{q - 2r})$ and $\theta \wedge L^r L_2 (\cE^{q - 1 - 2r})$ ($r \geq 0$, $0 \leq q - 2r \leq n$, etc.),
	and $L^r \colon L_2 (\cE^j) \to L^r L_2 (\cE^j)$ is a nonzero constant multiple of an isometry for $r \leq n - j$ and is $0$ for $r > n-j$.
	By \cref{cor:basis-low} and \cref{prop:basis-middle}, each element of the orthonormal bases of $L_2 (\cE^j)$ ($j \leq n-1$) and of $\cK^{\perp} \subset L_2 (\cE^n)$ is a constant multiple of an element of $S (\phi)$ for exactly one $\phi \in \mathfrak{G}_0 \cup \cdots \cup \mathfrak{G}_{n-1}$, and conversely each element of $S (\phi)$ is a constant multiple of an element of these bases (see the proof of \cref{prop:multiplet-invariant}).
	We have $L_2 (\cE^n) = \cK^{\perp} \oplus \cK$, and $L^r \cK = 0$ for $r \geq 1$.
	The assertion follows.
\end{proof}

\begin{proposition}
	\label{prop:K-basis}
	$\cK$ has an orthonormal basis consisting of elements $\omega$ of $\cK_{\infty}$ with $\cL_T \omega = \ii \lambda_T \omega$ ($\lambda_T \in \mathbb{R}$).
	For such $\omega$ we have $\Delta_{\deRham} \omega = \lambda_T^2 \omega$, and for any $c > 0$ there are only finitely many basis elements with $\lambda_T^2 \leq c$.
\end{proposition}

\begin{proof}
	For an eigenvalue $\mu$ of $\Delta_{\deRham}$, let $E_{\mu}$ be the eigenspace and $\Pi_{\mu}$ the orthogonal projection onto it.
	By \cref{prop:heat} (1), $E_{\mu}$ is a finite-dimensional space of smooth forms, and $L_2 \Omega^{\bullet} (M , E) = \bigoplus_{\mu} E_{\mu}$.
	By \cref{prop:completeness}, $\cW^{\perp}$ is the Hilbert direct sum of the $V (\phi)$ ($\phi \in \mathfrak{G}_0 \cup \cdots \cup \mathfrak{G}_{n-1}$).
	Since each $V (\phi)$ is a finite-dimensional space preserved by $\Delta_{\deRham}$ (\cref{prop:multiplet-invariant} (3)), it is spanned by eigenvectors of $\Delta_{\deRham}$.
	Hence $\Pi_{\mu} \cW^{\perp} \subset \cW^{\perp}$, and since $\Pi_{\mu}$ is self-adjoint, $\Pi_{\mu} \cW \subset \cW$.
	Since $\Pi_{\mu}$ preserves degrees, $\Pi_{\mu} \cK \subset \cW \cap L_2 \Omega^n (M , E) = \cK$.
	Therefore $\cK$ is the Hilbert direct sum of the $\cK \cap E_{\mu}$, and $\cK \cap E_{\mu}$ is a finite-dimensional space contained in $\cK_{\infty}$.
	$\cL_T$ commutes with $\Delta_{\deRham}$ (\cref{prop:LT}) and preserves $\cK_{\infty}$ (\cref{prop:K}).
	Hence $\cL_T$ is a skew-adjoint operator preserving $\cK \cap E_{\mu}$, and can be diagonalized.
	This proves the first half.
	By \cref{prop:K}, for $\omega \in \cK_{\infty}$ with $\cL_T \omega = \ii \lambda_T \omega$ we have
	$d^{\adjoint} \omega = 0$ and $\Delta_{\deRham} \omega = d^{\adjoint} ( \theta \wedge \cL_T \omega ) = - \cL_T^2 \omega = \lambda_T^2 \omega$.
	The last assertion follows since $E_{\mu}$ is finite dimensional and the eigenvalues of $\Delta_{\deRham}$ accumulate only at $+ \infty$.
\end{proof}

\begin{definition}
	\label{def:generators-middle}
	Let $\mathfrak{G}_n$ be the orthonormal basis of \cref{prop:K-basis}, and call its elements generators of $\cE^n$.
	We say that $\omega \in \mathfrak{G}_n$ is of type (H) if $\lambda_T = 0$, and of type (B) if $\lambda_T \neq 0$.
	Put $S (\omega) := \{ \omega \}$ and $V (\omega) := \operatorname{span} \{ \omega , \theta \wedge \omega \}$.
	Let $\mathfrak{G} := \mathfrak{G}_0 \cup \cdots \cup \mathfrak{G}_n$.
\end{definition}

\begin{theorem}
	\label{thm:multiplet-decomposition}
	\begin{enumerate}
		\item[{\rm (1)}]
		$L_2 \Omega^{\bullet} (M , E)$ is the Hilbert direct sum of the $V (\phi)$ ($\phi \in \mathfrak{G}$).
		Each $V (\phi)$ is a finite-dimensional space of smooth forms preserved by $d$, $d^{\adjoint}$, and $\Delta_{\deRham}$.
		\item[{\rm (2)}]
		For $0 \leq k \leq n$, $V (\phi) \cap \cE^k$ is spanned by $S (\phi) \cap \cE^k$, and
		$L_2 (\cE^k)$ is the Hilbert direct sum of the $V (\phi) \cap \cE^k$ ($\phi \in \mathfrak{G}$).
	\end{enumerate}
\end{theorem}

\begin{proof}
	(1) follows from \cref{prop:completeness,prop:K-basis}, \cref{prop:multiplet-invariant}, and \cref{prop:K} (which shows that $V (\omega)$ is preserved by $d$ and $d^{\adjoint}$).
	(2) follows from \cref{cor:basis-low}, \cref{prop:basis-middle}, \cref{prop:K-basis}, and the proof of \cref{prop:multiplet-invariant}.
\end{proof}

\subsection{The Rumin Laplacian on multiplets}
\label{subsec:rumin-on-multiplet}

\begin{proposition}
	\label{prop:rumin-eigen}
	Let $\phi \in \mathfrak{G}$.
	For $0 \leq k \leq n$, $V (\phi) \cap \cE^k$ is preserved by $\Delta_{\RN}$, and the eigenvalues of $\Delta_{\RN}$ on it are as follows,
	where $\lambda_{10}$, $\lambda_{01}$, $\lambda_T$ are those of $\phi$.
	\begin{itemize}
		\item
		Type (H): $0$.
		\item
		Type (B): $\lambda_T^2$.
		\item
		Types (C), (D): $\Delta_{\RN} = ( \lambda_{10} + \lambda_{01} )^2$ on $V (\phi) \cap \cE^k$.
	\end{itemize}
\end{proposition}

\begin{proof}
	For $k \leq n-1$ this follows from \cref{cor:basis-low}.
	Let $k = n$ in what follows.
	By \cref{thm:multiplet-decomposition} (2), $L_2 (\cE^n)$ is the Hilbert direct sum of the following blocks $U$.
	\begin{enumerate}
		\item[{\rm (i)}]
		$U = \operatorname{span} \{ \omega \}$ ($\omega \in \mathfrak{G}_n$).
		\item[{\rm (ii)}]
		$U = \operatorname{span} \{ A \}$ or $\operatorname{span} \{ B \}$ (when $\phi \in \mathfrak{G}_{n-1}$ is of type (C); whichever of $A$, $B$ is nonzero).
		\item[{\rm (iii)}]
		$U = \operatorname{span} \{ A , B \}$ (when $\phi \in \mathfrak{G}_{n-1}$ is of type (D)).
		\item[{\rm (iv)}]
		$U = \operatorname{span} \{ C \}$ (when $\chi \in \mathfrak{G}_{n-2}$ is of type (D); $C = C (\chi)$).
	\end{enumerate}
	Since $\cE^{n+1} = \theta \wedge \cE^n$ and $\theta \wedge$ is isometric, $L_2 (\cE^{n+1})$ is the Hilbert direct sum of the $\theta \wedge U$.

	First we show $D U \subset \theta \wedge U$ for each block.
	For $f \in \cE^n$, $\Lambda d_H f = \ii ( \bar{\partial}_b^{\adjoint} - \partial_b^{\adjoint} ) f$ is primitive (\cref{prop:kahler-b} (3), \cref{prop:projection} (1)).
	Writing $d_H f = L y$ ($y \in {\bwedge}^{n-1} H^*$) and decomposing $y = \sum_r L^r y_r$ ($y_r$ primitive), we have $\Lambda L y = \sum_r (r+1)^2 L^r y_r$ by \cref{prop:lefschetz} (2).
	Since this is primitive, $y = y_0 = \Lambda d_H f$.
	Hence by (\ref{eq:D}),
	\begin{align}
		D f = \theta \wedge \bigl( \cL_T f + \ii d_H ( \bar{\partial}_b^{\adjoint} - \partial_b^{\adjoint} ) f \bigr) .
		\label{eq:D-kahler}
	\end{align}
	In (i), $D \omega = \ii \lambda_T \theta \wedge \omega$ by \cref{prop:K}.
	In (ii), $A = \partial_{\RN} \phi = d_{\RN} \phi$ (or $B = d_{\RN} \phi$), so $D A = 0$ by \cref{prop:D}.
	In (iv), $C = (a_{n-2} a_{n-1})^{-1} \partial_{\RN} \bar{\partial}_{\RN} \chi = (a_{n-2} a_{n-1})^{-1} d_{\RN} \bar{\partial}_{\RN} \chi$ (since $\bar{\partial}_{\RN}^2 \chi = 0$ by \cref{prop:del-E-square}), so $D C = 0$.
	In (iii), $m = 1$, and by \cref{prop:generator} (3), $\partial_b^{\adjoint} A = \lambda_{10} \phi$, $\bar{\partial}_b^{\adjoint} A = 0$, $\partial_b^{\adjoint} B = 0$, and $\bar{\partial}_b^{\adjoint} B = \lambda_{01} \phi$.
	By (\ref{eq:D-kahler}) and $d_H \phi = A + B$,
	\begin{align}
		D A = - \ii \, \theta \wedge ( \lambda_{01} A + \lambda_{10} B ) ,
		\qquad
		D B = \ii \, \theta \wedge ( \lambda_{01} A + \lambda_{10} B )
		\label{eq:D-AB}
	\end{align}
	(we used $\lambda_T - \lambda_{10} = - \lambda_{01}$ and $\lambda_T + \lambda_{01} = \lambda_{10}$).

	Next we show $D^{\adjoint} ( \theta \wedge U ) \subset U$.
	Let $y \in \theta \wedge U$.
	For an element $x$ of another block $U'$, $( D^{\adjoint} y , x ) = ( y , D x ) = 0$ (since $D x \in \theta \wedge U'$).
	Since $D^{\adjoint} y$ is smooth, the Hilbert direct sum property of the blocks gives $D^{\adjoint} y \in U$.
	Similarly $d_{\RN} d_{\RN}^{\adjoint}$ preserves each block (this can also be checked by the computation below).
	Therefore each block is preserved by $\Delta_{\RN} = ( d_{\RN} d_{\RN}^{\adjoint} )^2 + D^{\adjoint} D$.

	We compute the eigenvalues.
	On $\cE^n$ we have $d_{\RN}^{\adjoint} = \partial_{\RN}^{\adjoint} + \bar{\partial}_{\RN}^{\adjoint} = \partial_b^{\adjoint} + \bar{\partial}_b^{\adjoint}$ ($a_{n-1} = 1$).
	(i) Since $d_{\RN}^{\adjoint} \omega = 0$, we have $\Delta_{\RN} \omega = D^{\adjoint} D \omega = c \, \omega$ with $c = \| D \omega \|^2 / \| \omega \|^2 = \lambda_T^2$.
	(ii) For example, when $A \neq 0 = B$, we have $d_{\RN}^{\adjoint} A = \lambda_{10} \phi$ and $d_{\RN} d_{\RN}^{\adjoint} A = \lambda_{10} ( A + B ) = \lambda_{10} A$, and since $D A = 0$, $\Delta_{\RN} A = \lambda_{10}^2 A$.
	(iii) Put $u := A + B = d_{\RN} \phi$; then $d_{\RN}^{\adjoint} u = ( \lambda_{10} + \lambda_{01} ) \phi$, $d_{\RN} d_{\RN}^{\adjoint} u = ( \lambda_{10} + \lambda_{01} ) u$, and $D u = 0$, so $\Delta_{\RN} u = ( \lambda_{10} + \lambda_{01} )^2 u$.
	Put $w := \lambda_{01} A - \lambda_{10} B$; then $( u , w ) = 0$ by \cref{prop:generator} (4), and $d_{\RN}^{\adjoint} w = 0$.
	Since $\Delta_{\RN}$ is formally self-adjoint and preserves $U$, $( \Delta_{\RN} w , u ) = ( w , \Delta_{\RN} u ) = 0$ gives $\Delta_{\RN} w = c \, w$, and
	by (\ref{eq:D-AB}), $D w = - \ii ( \lambda_{10} + \lambda_{01} ) \theta \wedge ( \lambda_{01} A + \lambda_{10} B )$, so
	\begin{align*}
		c
		= \frac{ \| D w \|^2 }{ \| w \|^2 }
		= ( \lambda_{10} + \lambda_{01} )^2 \frac{ \lambda_{01}^2 \lambda_{10} + \lambda_{10}^2 \lambda_{01} }{ \lambda_{01}^2 \lambda_{10} + \lambda_{10}^2 \lambda_{01} }
		= ( \lambda_{10} + \lambda_{01} )^2
	\end{align*}
	($\| \phi \| = 1$, $\| A \|^2 = \lambda_{10}$, $\| B \|^2 = \lambda_{01}$).
	(iv) Put $C' := \partial_{\RN} \bar{\partial}_{\RN} \chi$.
	Using \cref{prop:commute-E} on $\cE^{n-1}$ and \cref{prop:intertwine},
	\begin{align*}
		\partial_{\RN}^{\adjoint} C'
		& = \Delta_{\partial_{\RN}} \bar{\partial}_{\RN} \chi - \partial_{\RN} \partial_{\RN}^{\adjoint} \bar{\partial}_{\RN} \chi
		= \lambda_{10} \bar{\partial}_{\RN} \chi + \partial_{\RN} \bar{\partial}_{\RN} \partial_{\RN}^{\adjoint} \chi
		= \lambda_{10} \bar{\partial}_{\RN} \chi ,
		\\
		\bar{\partial}_{\RN}^{\adjoint} C'
		& = - \partial_{\RN} \bar{\partial}_{\RN}^{\adjoint} \bar{\partial}_{\RN} \chi
		= - \lambda_{01} \partial_{\RN} \chi .
	\end{align*}
	Hence, by \cref{prop:del-E-square},
	$d_{\RN} d_{\RN}^{\adjoint} C' = \lambda_{10} ( \partial_{\RN} + \bar{\partial}_{\RN} ) \bar{\partial}_{\RN} \chi - \lambda_{01} ( \partial_{\RN} + \bar{\partial}_{\RN} ) \partial_{\RN} \chi = ( \lambda_{10} + \lambda_{01} ) C'$,
	and together with $D C' = 0$ we get $\Delta_{\RN} C' = ( \lambda_{10} + \lambda_{01} )^2 C'$.
\end{proof}

\begin{corollary}
	\label{cor:spectra}
	\begin{enumerate}
		\item[{\rm (1)}]
		For $0 \leq q \leq 2n+1$, the eigenvalues of $\Delta_{\deRham} |_{\Omega^q (M , E)}$ are (with multiplicity) the union of the eigenvalues of $\Delta_{\deRham} |_{V (\phi) \cap \Omega^q (M , E)}$ ($\phi \in \mathfrak{G}$).
		\item[{\rm (2)}]
		For $0 \leq k \leq n$, $L_2 (\cE^k)$ has an orthonormal basis consisting of smooth eigenforms of $\Delta_{\RN}$, and each eigenvalue has finite multiplicity.
		The eigenvalues of $\Delta_{\RN} |_{\cE^k}$ are (with multiplicity) the union of the eigenvalues of $\Delta_{\RN} |_{V (\phi) \cap \cE^k}$ ($\phi \in \mathfrak{G}$).
		Every smooth eigenform of $\Delta_{\RN}$ is a finite linear combination of elements of this basis with the same eigenvalue.
	\end{enumerate}
\end{corollary}

\begin{proof}
	(1) follows from \cref{thm:multiplet-decomposition} (1).
	Indeed, for an eigenform $u$ of $\Delta_{\deRham}$ with eigenvalue $\mu$ and an eigenform $e$ in $V (\phi)$ with eigenvalue $\mu'$, we have $\mu ( u , e ) = ( \Delta_{\deRham} u , e ) = \mu' ( u , e )$, so $u$ is a linear combination of basis elements with eigenvalue $\mu$.
	The first assertion of (2) follows from \cref{prop:heat-rumin} (1).
	The second assertion follows from \cref{thm:multiplet-decomposition} (2) and \cref{prop:rumin-eigen} by the same argument as in (1).
	The last assertion follows by the same argument as in (1).
\end{proof}

\subsection{The Hodge-de Rham Laplacian on multiplets}
\label{subsec:dR-on-multiplet}

For a complex of finite-dimensional inner product spaces $V = \bigoplus_q V_q$, $d_q \colon V_q \to V_{q+1}$, put $\Delta := d d^{\adjoint} + d^{\adjoint} d$.
Then $V_q = \Ker \Delta \oplus \Ima d_{q-1} \oplus \Ima d_q^{\adjoint}$, with $\Delta = d_q^{\adjoint} d_q$ on $\Ima d_q^{\adjoint}$ and $\Delta = d_{q-1} d_{q-1}^{\adjoint}$ on $\Ima d_{q-1}$.
The nonzero eigenvalues of $d_{q-1} d_{q-1}^{\adjoint}$ and $d_{q-1}^{\adjoint} d_{q-1}$ coincide with multiplicity.
Hence, putting $N_q (s) := \sum \mu^{-s}$ (where $\mu$ runs over the nonzero eigenvalues of $d_q^{\adjoint} d_q$ with multiplicity), the sum over the nonzero eigenvalues of $\Delta |_{V_q}$ is $N_q + N_{q-1}$, and
\begin{align}
	\sum_q (-1)^q q \, ( N_q + N_{q-1} ) (s) = - \sum_q (-1)^q N_q (s) .
	\label{eq:coexact}
\end{align}
By \cref{prop:multiplet-invariant} (3) and \cref{prop:K}, we can consider $d_q := d |_{V (\phi) \cap \Omega^q (M , E)}$ on each $V (\phi)$.

\begin{proposition}
	\label{prop:dR-eigen}
	Let $\phi \in \mathfrak{G}_k$, let $\lambda_{10}$, $\lambda_{01}$, $\lambda_T$ be those of $\phi$, and let $m = n - k$.
	For types (C) and (D), put $R := \lambda_T^2 + m ( \lambda_{10} + \lambda_{01} ) > 0$, and define $v > 0$ by $v (v + m) = R$.
	For type (C), $v = \lambda_{10} + \lambda_{01} = | \lambda_T |$.
	Then the nonzero eigenvalues of $d_q^{\adjoint} d_q$ on $V (\phi)$ are as follows.
	\begin{itemize}
		\item
		Type (H): $(r+1)(m-r)$ in degree $k + 2r + 1$ ($0 \leq r \leq m-1$).
		\item
		Type (B): $\lambda_T^2$ in degree $n$.
		\item
		Type (C): $(v+j)(v+m-j)$ in degree $k + 2j$ ($0 \leq j \leq m$), and $(v+r+1)(v+m-r)$ in degree $k + 2r + 1$ ($0 \leq r \leq m-1$).
		\item
		Type (D): $(v+j)(v+m-j)$ in degree $k + 2j$ ($0 \leq j \leq m$; with multiplicity $2$ for $1 \leq j \leq m-1$ and $1$ for $j = 0 , m$), and
		$(v+r+1)(v+m-r)$ and $(v+r)(v+m-r-1)$ in degree $k + 2r + 1$ ($0 \leq r \leq m-1$).
	\end{itemize}
	Apart from these, $d_q^{\adjoint} d_q$ has no nonzero eigenvalues in degree $q$.
	In particular, the multiplets of types (B), (C), (D) do not meet the kernel of $\Delta_{\deRham}$, and for $\phi \in \mathfrak{G}_k$ of type (H) the intersection of its multiplet with $\Ker \Delta_{\deRham}$ is spanned by $\phi$ and $\theta \wedge L^m \phi$.
\end{proposition}

\begin{proof}
	Let $\| \phi \| = 1$, and use the normalization of the orthogonal basis of \cref{prop:multiplet-invariant} (1).
	By (\ref{eq:d-matrix}), $[ d_H , L ] = 0$, and $\cL_T = \ii \lambda_T$ on $V_H (\phi)$, for $\alpha \in S (\phi)$ we have
	\begin{align}
		d ( L^r \alpha ) = L^r d_H \alpha + \ii \lambda_T \, \theta \wedge L^r \alpha ,
		\qquad
		d ( \theta \wedge L^r \alpha ) = L^{r+1} \alpha - \theta \wedge L^r d_H \alpha .
		\label{eq:d-on-multiplet}
	\end{align}
	$d_H \alpha$ is given by \cref{prop:generator} (2).
	By \cref{prop:lefschetz} (2) and \cref{prop:generator} (4), putting $N_j := \| L^j \phi \|^2 = j! \, m! / (m-j)!$, the norms are
	\begin{align*}
		\| L^j A \|^2 & = (m-j) \lambda_{10} N_j ,
		&
		\| L^j B \|^2 & = (m-j) \lambda_{01} N_j ,
		\\
		\| L^{j+1} \phi \|^2 & = (j+1)(m-j) N_j ,
		&
		\| L^{j-1} A \|^2 & = j^{-1} \lambda_{10} N_j ,
		\\
		\| L^j C \|^2 & = (m-j)(m-j-1) \lambda_{10} \lambda_{01} N_j ,
		\\
		\| L^{j-1} C \|^2 & = j^{-1} (m-j) \lambda_{10} \lambda_{01} N_j .
	\end{align*}

	Type (H): Since $A = B = C = 0$ and $\lambda_T = 0$, we have $d ( L^r \phi ) = 0$ and $d ( \theta \wedge L^r \phi ) = L^{r+1} \phi$, and $\| L^{r+1} \phi \|^2 / \| L^r \phi \|^2 = (r+1)(m-r)$.
	$\phi$ and $\theta \wedge L^m \phi$ are annihilated by $d$ and $d^{\adjoint}$.

	Type (B): This follows from \cref{prop:K}.

	Type (D): First consider an even degree $q = k + 2j$ ($1 \leq j \leq m-1$).
	Take as an orthonormal basis of $V (\phi) \cap \Omega^q$ the normalizations of $L^j \phi$, $L^{j-1} C$, $\theta \wedge L^{j-1} A$, $\theta \wedge L^{j-1} B$,
	and as an orthonormal basis of $V (\phi) \cap \Omega^{q+1}$ the normalizations of $L^j A$, $L^j B$, $\theta \wedge L^j \phi$, $\theta \wedge L^{j-1} C$ (all nonzero).
	By (\ref{eq:d-on-multiplet}) and the above norms, the matrix of $d_q$ is
	\begin{align*}
		M_j :=
		\begin{pmatrix}
			\sqrt{(m-j) \lambda_{10}} & - \ii \sqrt{j \lambda_{01}} & \sqrt{j (m-j)} & 0
			\\
			\sqrt{(m-j) \lambda_{01}} & - \ii \sqrt{j \lambda_{10}} & 0 & \sqrt{j (m-j)}
			\\
			\ii \lambda_T & 0 & \ii \sqrt{j \lambda_{10}} & - \ii \sqrt{j \lambda_{01}}
			\\
			0 & \ii \lambda_T & \sqrt{(m-j) \lambda_{01}} & - \sqrt{(m-j) \lambda_{10}}
		\end{pmatrix} .
	\end{align*}
	For example, the second column is obtained from $d ( L^{j-1} C ) = - \ii \lambda_{01} L^j A - \ii \lambda_{10} L^j B + \ii \lambda_T \theta \wedge L^{j-1} C$ and
	$\| L^j A \| / \| L^{j-1} C \| = \sqrt{j / \lambda_{01}}$, $\| L^j B \| / \| L^{j-1} C \| = \sqrt{j / \lambda_{10}}$.
	A direct computation shows that the characteristic polynomial of $M_j^{\adjoint} M_j$ is
	\begin{align*}
		x^2 \bigl( x - ( R + j (m-j) ) \bigr)^2 .
	\end{align*}
	As a check, we note that $\tr ( M_j^{\adjoint} M_j ) = 2 ( R + j (m-j) )$ (the sum of the squared norms of the columns), and that the sum of the principal $2 \times 2$ minors of $M_j^{\adjoint} M_j$ is $( R + j (m-j) )^2$.
	Since $R + j (m-j) = (v + j)(v + m - j)$, the nonzero eigenvalue of $d_q^{\adjoint} d_q$ in degree $q$ is $(v+j)(v+m-j)$ (with multiplicity $2$).

	For $j = 0$, $V (\phi) \cap \Omega^k = \mathbb{C} \phi$, $d \phi = A + B + \ii \lambda_T \theta \wedge \phi$, and $\| d \phi \|^2 = m ( \lambda_{10} + \lambda_{01} ) + \lambda_T^2 = R = v (v+m)$.
	For $j = m$, since $L^{m-1} C = 0$ and $L^m A = L^m B = 0$, $V (\phi) \cap \Omega^{k+2m}$ is spanned by $L^m \phi$, $\theta \wedge L^{m-1} A$, $\theta \wedge L^{m-1} B$, and $V (\phi) \cap \Omega^{k+2m+1} = \mathbb{C} \, \theta \wedge L^m \phi$.
	$d_q$ is represented by the row vector $( \ii \lambda_T , \ \ii \sqrt{m \lambda_{10}} , \ - \ii \sqrt{m \lambda_{01}} )$, and the nonzero eigenvalue of $d_q^{\adjoint} d_q$ is $\lambda_T^2 + m ( \lambda_{10} + \lambda_{01} ) = (v+m) v$.

	Next consider an odd degree $q = k + 2r + 1$ ($0 \leq r \leq m-1$).
	Take as a basis of $V (\phi) \cap \Omega^q$ the normalizations of $L^r A$, $L^r B$, $\theta \wedge L^r \phi$, $\theta \wedge L^{r-1} C$,
	and as a basis of $V (\phi) \cap \Omega^{q+1}$ the normalizations of $L^{r+1} \phi$, $L^r C$, $\theta \wedge L^r A$, $\theta \wedge L^r B$,
	where we omit $\theta \wedge L^{r-1} C$ when $r = 0$ and $L^r C$ when $r = m-1$ (they are $0$).
	The matrix of $d_q$ is obtained from
	\begingroup
	\small
	\setlength{\arraycolsep}{2pt}
	\begin{align*}
		M'_r :=
		\begin{pmatrix}
			- \ii \sqrt{(r+1) \lambda_{10}} & \ii \sqrt{(r+1) \lambda_{01}} & \sqrt{(r+1)(m-r)} & 0
			\\
			- \sqrt{(m-r-1) \lambda_{01}} & \sqrt{(m-r-1) \lambda_{10}} & 0 & \sqrt{r (m-r-1)}
			\\
			\ii \lambda_T & 0 & - \sqrt{(m-r) \lambda_{10}} & \ii \sqrt{r \lambda_{01}}
			\\
			0 & \ii \lambda_T & - \sqrt{(m-r) \lambda_{01}} & \ii \sqrt{r \lambda_{10}}
		\end{pmatrix}
	\end{align*}
	\endgroup
	by removing the columns or rows corresponding to the omitted basis vectors.
	The removed column (the fourth column for $r = 0$) and row (the second row for $r = m-1$) are $0$ in $M'_r$, so we may compute with $M'_r$ itself below (removing them either removes one eigenvalue $0$ of $M'^{\adjoint}_r M'_r$ or changes nothing).
	A direct computation shows that the characteristic polynomial of $M'^{\adjoint}_r M'_r$ is, with $\alpha := (r+1)(m-r)$ and $\beta := r (m-r-1)$,
	\begin{align*}
		x^2 \bigl( x^2 - ( 2 R + \alpha + \beta ) x + (R + \alpha)(R + \beta) - R \bigr) .
	\end{align*}
	By $v^2 + m v = R$ and $\alpha - \beta = m$, the roots of the quadratic factor are
	\begin{align*}
		R + v + \alpha = (v + r + 1)(v + m - r) ,
		\quad
		R - v + \beta = (v + r)(v + m - r - 1)
	\end{align*}
	(their sum is $2R + \alpha + \beta$ and their product is $(R + \alpha)(R + \beta) - m v - v^2 = (R + \alpha)(R + \beta) - R$).
	Both are positive.

	Type (C): Consider the case $\lambda_{01} = 0 < \lambda_{10} = v$ (the case $\lambda_{10} = 0 < \lambda_{01}$ is similar).
	Then $B = C = 0$, and a basis of $V (\phi)$ consists of $L^j \phi$, $L^r A$, and their images under $\theta \wedge$.
	The formulas of \cref{prop:generator} (2) hold as they are with $B = C = 0$, so the matrix of $d_q$ is obtained from $M_j$, $M'_r$ by removing the rows and columns corresponding to $B$ and $C$.
	In even degree $k + 2j$ it is
	\begin{align*}
		\begin{pmatrix}
			\sqrt{(m-j) v} & \sqrt{j (m-j)}
			\\
			\ii v & \ii \sqrt{j v}
		\end{pmatrix}
	\end{align*}
	(for $j = 0$ remove the second column, and for $j = m$ remove the first row; they are $0$); its determinant is $0$, and the sum of the squared absolute values of its entries is $v^2 + m v + j (m-j) = (v+j)(v+m-j)$.
	In odd degree $k + 2r + 1$ it is
	\begin{align*}
		\begin{pmatrix}
			- \ii \sqrt{(r+1) v} & \sqrt{(r+1)(m-r)}
			\\
			\ii v & - \sqrt{(m-r) v}
		\end{pmatrix} ,
	\end{align*}
	whose determinant is $0$ and the sum of the squared absolute values of whose entries is $(v+r+1)(v+m-r)$.
	Since, for a matrix $X$ of rank $1$, the nonzero eigenvalue of $X^{\adjoint} X$ is the sum of the squared absolute values of its entries, we obtain the assertion.

	We show the last assertion.
	For types (C) and (D), the above computation shows that $\dim ( V (\phi) \cap \Omega^q ) = \rank d_q + \rank d_{q-1}$ in each degree $q$ (for type (D) the dimensions are $1, 3, 4, \ldots , 4, 3, 1$ and the ranks are $1, 2, \ldots , 2, 1$; for $m = 1$ the dimensions are $1, 3, 3, 1$ and the ranks are $1, 2, 1$; for type (C) the dimensions are $1, 2, \ldots , 2, 1$ and all ranks are $1$), so there is no kernel of $\Delta_{\deRham}$.
	The same holds for type (B).
\end{proof}

\begin{corollary}
	\label{cor:betti}
	For $0 \leq k \leq n$, the number of generators of type (H) in $\mathfrak{G}_k$ is $b_k$.
\end{corollary}

\begin{proof}
	By the Hodge theorem with coefficients in a flat unitary bundle, $\dim ( \Ker \Delta_{\deRham} \cap \Omega^k (M , E) ) = \dim H^k (M ; E) = b_k$.
	By \cref{thm:multiplet-decomposition} (1) and \cref{prop:dR-eigen}, $\Ker \Delta_{\deRham}$ is spanned by $\phi$ (of degree $j$) and $\theta \wedge L^{n-j} \phi$ (of degree $2n+1-j \geq n+1$) for $\phi \in \mathfrak{G}_j$ of type (H).
	Since $k \leq n$, the harmonic forms of degree $k$ are spanned by the generators of type (H) in $\mathfrak{G}_k$.
\end{proof}

\subsection{\texorpdfstring{Comparison of $\kappa_{\deRham}$ and $\kappa_{\RN}$ multiplet by multiplet}{Comparison by multiplets}}
\label{subsec:kappa-multiplet}

\begin{definition}
	\label{def:Phi}
	For an integer $m \geq 0$, $v > 0$, and $s \in \mathbb{C}$ we put
	\begin{align*}
		\Phi_m (v ; s)
		& :=
			\sum_{j=0}^{m} \bigl( (v+j) (v+m-j) \bigr)^{-s}
		\\
		& \qquad
			- \sum_{j=0}^{m-1} \bigl( (v+j+1) (v+m-j) \bigr)^{-s}
			- v^{-2s} .
	\end{align*}
	Note that $\Phi_0 = 0$.
\end{definition}

For $\phi \in \mathfrak{G}$ we put
\begin{align*}
	\kappa_{\deRham}^{\phi} (s)
	& := \sum_{q=0}^{2n+1} (-1)^q q \, \zeta \bigl( \Delta_{\deRham} |_{V (\phi) \cap \Omega^q (M , E)} \bigr) (s) ,
	\\
	\kappa_{\RN}^{\phi} (s)
	& := \sum_{k=0}^{n} (-1)^{k+1} (n+1-k) \, \zeta \bigl( \Delta_{\RN} |_{V (\phi) \cap \cE^k} \bigr) (s)
\end{align*}
(these are finite sums).

\begin{proposition}
	\label{prop:kappa-multiplet}
	Let $\phi \in \mathfrak{G}_k$, $m = n-k$, and let $v$ be as in \cref{prop:dR-eigen}.
	\begin{itemize}
		\item
		Type (H): $\kappa_{\deRham}^{\phi} (s) = (-1)^k \sum_{r=1}^{m} \bigl( r (m-r+1) \bigr)^{-s}$ and $\kappa_{\RN}^{\phi} (s) = 0$.
		\item
		Type (B): $\kappa_{\deRham}^{\phi} (s) = \kappa_{\RN}^{\phi} (s) = - (-1)^n | \lambda_T |^{-2s}$.
		\item
		Type (C): $\kappa_{\deRham}^{\phi} (s) = - (-1)^k \bigl( \Phi_m (v ; s) + v^{-2s} \bigr)$ and $\kappa_{\RN}^{\phi} (s) = - (-1)^k v^{-2s}$.
		\item
		Type (D): $\kappa_{\deRham}^{\phi} (s) = - (-1)^k \bigl( \Phi_m (v ; s) - \Phi_{m-1} (v ; s) \bigr)$ and $\kappa_{\RN}^{\phi} (s) = 0$.
	\end{itemize}
\end{proposition}

\begin{proof}
	$\kappa_{\deRham}^{\phi}$ is obtained from (\ref{eq:coexact}) and \cref{prop:dR-eigen}.
	For type (H), rewrite $- \sum_{r=0}^{m-1} (-1)^{k+2r+1} ( (r+1)(m-r) )^{-s}$ in terms of $r+1$.
	For type (C), with $X_j := ( (v+j)(v+m-j) )^{-s}$ and $Y_r := ( (v+r+1)(v+m-r) )^{-s}$,
	$\kappa_{\deRham}^{\phi} = - (-1)^k ( \sum_{j=0}^m X_j - \sum_{r=0}^{m-1} Y_r ) = - (-1)^k ( \Phi_m + v^{-2s} )$.
	For type (D), with moreover $X'_r := ( (v+r)(v+m-1-r) )^{-s}$,
	$\kappa_{\deRham}^{\phi} = - (-1)^k ( X_0 + X_m + 2 \sum_{j=1}^{m-1} X_j - \sum_{r=0}^{m-1} ( Y_r + X'_r ) )$.
	On the other hand, the terms of the second sum in the definition of $\Phi_{m-1}$ are $( (v+j+1)(v+m-1-j) )^{-s} = X_{j+1}$ ($0 \leq j \leq m-2$), and the terms of the first sum are $X'_j$, so
	$\Phi_m - \Phi_{m-1} = \sum_{j=0}^m X_j + \sum_{j=1}^{m-1} X_j - \sum_{r=0}^{m-1} Y_r - \sum_{r=0}^{m-1} X'_r$, and the two coincide.
	Type (B) follows from \cref{prop:dR-eigen} and \cref{prop:rumin-eigen}.

	$\kappa_{\RN}^{\phi}$ is obtained from \cref{prop:rumin-eigen} and \cref{thm:multiplet-decomposition} (2).
	For type (H), all eigenvalues are $0$.
	For type (C), $V (\phi) \cap \cE^k = \mathbb{C} \phi$ and $V (\phi) \cap \cE^{k+1} = \mathbb{C} A$ (or $\mathbb{C} B$), and both eigenvalues are $( \lambda_{10} + \lambda_{01} )^2 = v^2$, so
	$\kappa_{\RN}^{\phi} = (-1)^{k+1} (m+1) v^{-2s} + (-1)^{k+2} m v^{-2s} = - (-1)^k v^{-2s}$.
	For type (D), there are eigenforms with eigenvalue $( \lambda_{10} + \lambda_{01} )^2$: one in degree $k$, two in degree $k+1$, and one in degree $k+2$ (when $m \geq 2$), so the coefficient is $(-1)^{k+1} ( (m+1) - 2m + (m-1) ) = 0$ (also $(-1)^{k+1} ( 2 - 2 ) = 0$ when $m = 1$).
	For type (B), $V (\phi) \cap \cE^n = \mathbb{C} \phi$, and $\kappa_{\RN}^{\phi} = (-1)^{n+1} \lambda_T^{-2s}$.
\end{proof}

\begin{corollary}
	\label{cor:convergence}
	Let $\sigma > n + 1/2$. Then
	\begin{align*}
		\sum_{\phi \in \mathfrak{G}} \sum_{q} \zeta \bigl( \Delta_{\deRham} |_{V (\phi) \cap \Omega^q} \bigr) (\sigma) < \infty ,
		\qquad
		\sum_{\phi \in \mathfrak{G}} \sum_{k=0}^n \zeta \bigl( \Delta_{\RN} |_{V (\phi) \cap \cE^k} \bigr) (\sigma) < \infty .
	\end{align*}
	For $\phi \in \mathfrak{G}_k$ of type (C) or (D), write $v_{\phi}$ for the $v$ of \cref{prop:dR-eigen}.
	Moreover, over $\phi \in \mathfrak{G}_k$ of types (C) and (D), $\sum_{\phi} | \Phi_{n-k} (v_{\phi} ; s) |$ and $\sum_{\phi} | \Phi_{n-k-1} (v_{\phi} ; s) |$ converge uniformly on $\Real s = \sigma$.
	Therefore the series defining $\kappa_{\deRham}$ and $\kappa_{\RN}$ converge absolutely for $\Real s > n + 1/2$, and there
	\begin{align}
		\kappa_{\deRham} (s) = \sum_{\phi \in \mathfrak{G}} \kappa_{\deRham}^{\phi} (s) ,
		\qquad
		\kappa_{\RN} (s) = \sum_{\phi \in \mathfrak{G}} \kappa_{\RN}^{\phi} (s) .
		\label{eq:sum-over-multiplets}
	\end{align}
\end{corollary}

\begin{proof}
	The first sum equals $\sum_q \zeta ( \Delta_{\deRham} |_{\Omega^q} ) (\sigma)$ (\cref{cor:spectra} (1)), which is finite by \cref{prop:heat} (2).
	Consider the second sum.
	The contribution of type (H) is $0$.
	For $\omega$ of type (B), the eigenvalue $\lambda_T^2$ of $\Delta_{\RN}$ is also the eigenvalue of $\Delta_{\deRham}$ for $\omega$.
	For $\phi \in \mathfrak{G}_k$ of type (C) or (D), the eigenvalues of $\Delta_{\RN}$ in $V (\phi)$ are $\rho := ( \lambda_{10} + \lambda_{01} )^2$ (at most $4$ of them), and $\phi$ is an eigenform of $\Delta_{\deRham}$ with eigenvalue $R = \lambda_T^2 + m \sqrt{\rho} \leq \rho + m \sqrt{\rho}$.
	If $\rho \geq 1$, then $R \leq (m+1) \rho \leq (n+1) \rho$, and $\rho^{-\sigma} \leq (n+1)^{\sigma} R^{-\sigma}$.
	The $\phi$ with $\rho < 1$ satisfy $R < n+1$ and are mutually orthogonal eigenforms of $\Delta_{\deRham}$, so there are only finitely many of them.
	Hence the second sum is bounded by a constant multiple of the first sum plus a finite sum.

	The bases of the terms of $\Phi_m (v ; s)$ are $(v+j)(v+m-j) \geq R$, $(v+j+1)(v+m-j) \geq R$, and $v^2$, and if $v \geq 1$ then $v^2 \geq R / (m+1)$.
	The bases of the terms of $\Phi_{m-1} (v ; s)$ are also at least $v^2$, hence at least $R / (m+1)$ if $v \geq 1$.
	Each $\Phi$ has at most $2m+2$ terms.
	Since there are only finitely many $\phi$ with $v < 1$, the assertion follows similarly.
	(\ref{eq:sum-over-multiplets}) follows from \cref{cor:spectra} and absolute convergence.
\end{proof}

\begin{theorem}
	\label{thm:exact}
	Let $\mathfrak{G}_k^{\mathrm{C}}$ and $\mathfrak{G}_k^{\mathrm{D}}$ denote the sets of elements of $\mathfrak{G}_k$ of types (C) and (D), respectively.
	For $\Real s > n + 1/2$,
	\begin{align}
		\kappa_{\deRham} (s) - \kappa_{\RN} (s)
		& =
			\sum_{k=0}^{n} (-1)^k b_k \sum_{r=1}^{n-k} \bigl( r (n-k-r+1) \bigr)^{-s}
		\notag \\
		& \quad
			- \sum_{k=0}^{n-1} (-1)^k
			\Bigl(
				\sum_{\phi \in \mathfrak{G}_k^{\mathrm{C}} \cup \mathfrak{G}_k^{\mathrm{D}}} \Phi_{n-k} (v_{\phi} ; s)
				- \sum_{\phi \in \mathfrak{G}_k^{\mathrm{D}}} \Phi_{n-k-1} (v_{\phi} ; s)
			\Bigr) .
		\label{eq:exact}
	\end{align}
	The series on the right-hand side converge absolutely.
\end{theorem}

\begin{proof}
	Substitute \cref{prop:kappa-multiplet} into (\ref{eq:sum-over-multiplets}) and use \cref{cor:betti}.
	The absolute convergence follows from \cref{cor:convergence}.
\end{proof}

\section{The Ray-Singer torsion and the contact torsion}
\label{sec:torsion}

In this section we prove \cref{thm:main}.
The first line of (\ref{eq:exact}) is a finite sum, and each term of the second line has a zero of order $2$ at $s = 0$ (\cref{prop:double-zero}).
To continue the second line analytically, we rearrange it into a sum over the spectra of the elliptic operators $P_l$ of \cref{prop:elliptic} (\cref{prop:resummation}).

\subsection{\texorpdfstring{Properties of $\Phi_m$}{Properties of Phi}}
\label{subsec:Phi}

\begin{proposition}
	\label{prop:double-zero}
	For any $m \geq 0$ and $v > 0$ we have $\Phi_m (v ; 0) = 0$ and $\partial_s \Phi_m (v ; 0) = 0$.
\end{proposition}

\begin{proof}
	$\Phi_m (v ; 0) = (m+1) - m - 1 = 0$.
	Moreover,
	\begin{align*}
		- \partial_s \Phi_m (v ; 0)
		& =
			\sum_{j=0}^{m} \log \bigl( (v+j)(v+m-j) \bigr)
		\\
		& \quad
			- \sum_{j=0}^{m-1} \log \bigl( (v+j+1)(v+m-j) \bigr)
			- 2 \log v
		\\
		& =
			2 \sum_{j=0}^{m} \log (v+j)
			- 2 \sum_{j=1}^{m} \log (v+j)
			- 2 \log v
		= 0 .
	\end{align*}
\end{proof}

For an integer $l \geq 1$, with $h := l/2$, we define a finite set $\mathcal{S}_l$ of triples $(\epsilon , a , b)$ of a sign and real numbers by
\begin{align*}
	\mathcal{S}_l
	:= {}
	& \phantom{{}\cup{}} \{ (+1 , \ j - h , \ h - j ) \mid 0 \leq j \leq l \}
	\\
	& \cup \{ (+1 , \ j + 1 - h , \ h - 1 - j ) \mid 0 \leq j \leq l-2 \}
	\\
	& \cup \{ (-1 , \ j + 1 - h , \ h - j ) \mid 0 \leq j \leq l-1 \}
	\\
	& \cup \{ (-1 , \ j - h , \ h - 1 - j ) \mid 0 \leq j \leq l-1 \}
\end{align*}
(counted with repetition).
For $(\epsilon , a , b) \in \mathcal{S}_l$ we have $| a | , | b | \leq h$.
For $| x | < 2/l$ and $s \in \mathbb{C}$ we put
\begin{align*}
	F_l (x , s) := \sum_{(\epsilon , a , b) \in \mathcal{S}_l} \epsilon \, (1 + a x)^{-s} (1 + b x)^{-s} .
\end{align*}
Here $(1 + a x)^{-s} := \exp ( - s \log (1 + a x) )$ ($\log$ is the principal value), and since $| a x | < 1$, $F_l$ is holomorphic on $\{ | x | < 2/l \} \times \mathbb{C}$.

\begin{proposition}
	\label{prop:parity}
	Let $l \geq 1$.
	\begin{enumerate}
		\item[{\rm (1)}]
		For $v > 0$ and $w := v + l/2$ we have $w^{2s} \bigl( \Phi_l (v ; s) - \Phi_{l-1} (v ; s) \bigr) = F_l (1/w , s)$.
		\item[{\rm (2)}]
		$F_l (-x , s) = F_l (x , s)$, $F_l (0 , s) = 0$, $F_l (x , 0) = 0$, and $\partial_s F_l (x , 0) = 0$.
		\item[{\rm (3)}]
		There exist entire functions $h_{l,p}$ ($p \geq 1$) on $\mathbb{C}$ such that, for $| x | < 2/l$,
		$F_l (x , s) = s^2 \sum_{p \geq 1} h_{l,p} (s) \, x^{2p}$.
		Moreover, for any compact set $K \subset \mathbb{C}$ there exists a constant $M_K$ such that $| h_{l,p} (s) | \leq M_K (2l/3)^{2p}$ for $s \in K$.
	\end{enumerate}
\end{proposition}

\begin{proof}
	(1)
	Putting $S_m := \sum_{j=0}^{m} ( (v+j)(v+m-j) )^{-s}$ and $T_m := \sum_{j=0}^{m-1} ( (v+j+1)(v+m-j) )^{-s}$,
	we have $\Phi_l - \Phi_{l-1} = S_l + T_{l-1} - T_l - S_{l-1}$.
	Each term of $S_l$, $T_{l-1}$, $T_l$, $S_{l-1}$ is of the form $( (w + a)(w + b) )^{-s}$, where $(a , b)$ are the second and third components of the four parts of $\mathcal{S}_l$, respectively.
	Since $w + a , w + b > 0$, we have $w^{2s} ( (w+a)(w+b) )^{-s} = (1 + a/w)^{-s} (1 + b/w)^{-s}$.

	(2)
	The elements of the first and second parts of $\mathcal{S}_l$ satisfy $b = -a$.
	The element $(-1 , j - h , h - 1 - j)$ of the fourth part with index $j$ is obtained from the element $(-1 , j + 1 - h , h - j)$ of the third part with index $j$ by replacing $(a , b)$ with $(-b , -a)$.
	Replacing $(a , b)$ with $(-a , -b)$ is the same as replacing $x$ with $-x$, and $(1 + a x)^{-s} (1 + b x)^{-s}$ is symmetric in $a$ and $b$, so $F_l (-x , s) = F_l (x , s)$.
	$F_l (0 , s)$ is the sum of the signs, $(l+1) + (l-1) - l - l = 0$.
	For $0 < x < 2/l$, with $v := 1/x - l/2 > 0$, (1) and \cref{prop:double-zero} give
	$F_l (x , 0) = 0$ and $\partial_s F_l (x , 0) = 2 \log w \cdot ( \Phi_l - \Phi_{l-1} ) (v ; 0) + \partial_s ( \Phi_l - \Phi_{l-1} ) (v ; 0) = 0$.
	Since these are holomorphic in $x$, they hold on the whole of $| x | < 2/l$ by the identity theorem.

	(3)
	By (2), $F_l (x , s) / s^2$ extends holomorphically to $\{ | x | < 2/l \} \times \mathbb{C}$.
	Denote it by $H (x , s)$. Since $H$ is even in $x$ and $H (0 , s) = 0$, it can be expanded as $H (x , s) = \sum_{p \geq 1} h_{l,p} (s) x^{2p}$.
	Let $\rho_0 := 3/(2l) < 2/l$, and let $\gamma \colon [0 , 2\pi] \to \mathbb{C}$, $\gamma (t) := \rho_0 e^{\ii t}$, be the path going once counterclockwise around the circle of radius $\rho_0$ centered at the origin.
	By Cauchy's integral formula,
	\begin{align*}
		h_{l,p} (s)
		& = \frac{1}{2 \pi \ii} \int_{\gamma} H (x , s) \, x^{-2p-1} \, dx
		\\
		& = \frac{1}{2 \pi} \int_0^{2\pi} H ( \rho_0 e^{\ii t} , s ) \, \rho_0^{-2p} e^{-2p \ii t} \, dt ,
	\end{align*}
	and since $H$ is holomorphic on $\{ | x | < 2/l \} \times \mathbb{C}$ and the image of $\gamma$ is compact, $h_{l,p}$ is an entire function of $s$.
	From the right-hand side, $| h_{l,p} (s) | \leq \max_{0 \leq t \leq 2\pi} | H ( \rho_0 e^{\ii t} , s ) | \, \rho_0^{-2p}$ (Cauchy's estimate).
\end{proof}

\subsection{Rearrangement into the spectra of elliptic operators}
\label{subsec:resummation}

For $1 \leq l \leq n$ and $0 \leq j \leq n-1$, let $P_l$ be the operator on $\cE^j$ defined by (\ref{eq:def-P}) with $c = l$.
By \cref{prop:elliptic}, $P_l$ and $P_l + l^2/4$ satisfy the assumptions of \cref{prop:heat} with $d = 2n+1$.
By \cref{cor:basis-low}, the positive eigenvalues of $P_l$ (with multiplicity) are the values on the basis elements of types (C) and (D),
\begin{align*}
	\mu_l (\phi) := \lambda_T (\phi)^2 + l \, ( \lambda_{10} (\phi) + \lambda_{01} (\phi) )
\end{align*}
(where $\phi$ is the generator of that basis element).
The kernel of $P_l$ is $\Ker \Delta_{\RN} \cap \cE^j$.
For $\mu > 0$, define $v > 0$ by $v (v + l) = \mu$, and put
\begin{align*}
	g_l (\mu ; s) := \Phi_l (v ; s) - \Phi_{l-1} (v ; s) .
\end{align*}
By \cref{prop:parity}, $g_l (\mu ; s) = w^{-2s} F_l (1/w , s)$ for $w := \sqrt{\mu + l^2/4} = v + l/2$.

\begin{proposition}
	\label{prop:resummation}
	For $\Real s > n + 1/2$,
	$X_{l,j} (s) := \sum_{\mu} g_l (\mu ; s)$ (where $\mu$ runs over the positive eigenvalues of $P_l |_{\cE^j}$ with multiplicity) converges absolutely, and
	\begin{align}
		&
		\sum_{k=0}^{n-1} (-1)^k
		\Bigl(
			\sum_{\phi \in \mathfrak{G}_k^{\mathrm{C}} \cup \mathfrak{G}_k^{\mathrm{D}}} \Phi_{n-k} (v_{\phi} ; s)
			- \sum_{\phi \in \mathfrak{G}_k^{\mathrm{D}}} \Phi_{n-k-1} (v_{\phi} ; s)
		\Bigr)
		\nonumber
		\\
		& \qquad
		=
			\sum_{l=1}^{n} \sum_{j=0}^{n-l} (-1)^j (n-l+1-j) \, X_{l,j} (s) .
		\label{eq:resummation}
	\end{align}
\end{proposition}

\begin{proof}
	We show absolute convergence.
	For $w \geq l$, by \cref{prop:parity} (3),
	\begin{align*}
		| g_l (\mu ; s) | \leq | s |^2 M_K \sum_{p \geq 1} \Bigl( \frac{2l}{3w} \Bigr)^{2p} w^{-2 \Real s} \leq C w^{-2 \Real s - 2} .
	\end{align*}
	There are only finitely many $\mu$ with $w < l$, and $w^2 \geq \mu$, so by \cref{prop:heat} (2) the sum converges absolutely for $\Real s > n + 1/2$.

	Fix $l$, and for elements $\phi$ of $\mathfrak{G}_k^{\mathrm{C}}$ and $\mathfrak{G}_k^{\mathrm{D}}$ put
	\begin{align*}
		c_k := \sum_{\phi \in \mathfrak{G}_k^{\mathrm{C}}} g_l ( \mu_l (\phi) ; s ) ,
		\qquad
		d_k := \sum_{\phi \in \mathfrak{G}_k^{\mathrm{D}}} g_l ( \mu_l (\phi) ; s )
	\end{align*}
	($0$ for $k < 0$).
	By \cref{cor:basis-low}, the basis elements of $\cE^j$ of types (C) and (D) are the normalizations of: the elements of $\mathfrak{G}_j^{\mathrm{C}} \cup \mathfrak{G}_j^{\mathrm{D}}$; $\partial_{\RN} \phi$ or $\bar{\partial}_{\RN} \phi$ (one) for $\phi \in \mathfrak{G}_{j-1}^{\mathrm{C}}$; $\partial_{\RN} \phi$ and $\bar{\partial}_{\RN} \phi$ (two) for $\phi \in \mathfrak{G}_{j-1}^{\mathrm{D}}$; and $\partial_{\RN} \bar{\partial}_{\RN} \chi$ (one) for $\chi \in \mathfrak{G}_{j-2}^{\mathrm{D}}$.
	Hence
	$X_{l,j} = c_j + d_j + c_{j-1} + 2 d_{j-1} + d_{j-2}$.
	For $0 \leq K \leq n-1$ we compute $\sum_{j=0}^{K} (-1)^j (K+1-j) X_{l,j}$.
	The coefficient of $c_k$ is $(-1)^k ( (K+1-k) - (K-k) ) = (-1)^k$ for $k \leq K-1$, and $(-1)^K$ for $k = K$.
	The coefficient of $d_k$ is $(-1)^k ( (K+1-k) - 2 (K-k) + (K-1-k) ) = 0$ for $k \leq K-1$ (for $k = K-1$, $X_{l,K+1}$ does not appear in the sum, but its weight $K-1-k$ is $0$),
	and $(-1)^K$ for $k = K$.
	Hence
	\begin{align}
		\sum_{j=0}^{K} (-1)^j (K+1-j) X_{l,j}
		= \sum_{k=0}^{K} (-1)^k c_k + (-1)^K d_K .
		\label{eq:telescoping}
	\end{align}

	On the other hand, since $\Phi_0 = 0$, we have $\Phi_m = \sum_{l=1}^{m} ( \Phi_l - \Phi_{l-1} )$.
	For $\phi \in \mathfrak{G}_k$ of type (C), $\lambda_{10} + \lambda_{01} = | \lambda_T | = v_{\phi}$, and $v_{\phi} ( v_{\phi} + l ) = \mu_l (\phi)$ for all $l$, so
	$\Phi_{n-k} (v_{\phi} ; s) = \sum_{l=1}^{n-k} g_l ( \mu_l (\phi) ; s )$.
	For $\phi \in \mathfrak{G}_k$ of type (D), $v_{\phi} ( v_{\phi} + n - k ) = R = \mu_{n-k} (\phi)$, so
	$\Phi_{n-k} (v_{\phi} ; s) - \Phi_{n-k-1} (v_{\phi} ; s) = g_{n-k} ( \mu_{n-k} (\phi) ; s )$.
	Therefore, grouping by $l$ (the order of summation may be interchanged by absolute convergence), the left-hand side of (\ref{eq:resummation}) is
	\begin{align*}
		\sum_{l=1}^{n} \Bigl( \sum_{k=0}^{n-l} (-1)^k c_k^{(l)} + (-1)^{n-l} d_{n-l}^{(l)} \Bigr)
	\end{align*}
	(where $c_k^{(l)}$ and $d_k^{(l)}$ are the above $c_k$ and $d_k$ with the dependence on $l$ made explicit).
	Applying (\ref{eq:telescoping}) with $K = n - l$ gives the right-hand side.
\end{proof}

\subsection{\texorpdfstring{Proof of \cref{thm:main}}{Proof of the main theorem}}
\label{subsec:proof-main}

\begin{proposition}
	\label{prop:X-continuation}
	Let $1 \leq l \leq n$ and $0 \leq j \leq n-1$.
	Then $X_{l,j} (s)$ extends meromorphically to $\Real s > -1/2$, is holomorphic near $s = 0$, and $X_{l,j} (0) = X'_{l,j} (0) = 0$.
\end{proposition}

\begin{proof}
	Let $\mu$ be a positive eigenvalue of $P_l |_{\cE^j}$, and put $w_{\mu} := \sqrt{\mu + l^2/4}$.
	There are only finitely many $\mu$ with $w_{\mu} < l$, and their contribution $\sum_{w_{\mu} < l} g_l (\mu ; s)$ is an entire function with a zero of order $2$ at $s = 0$ by \cref{prop:double-zero}.
	Put $N := n$.
	For $w \geq l$, by \cref{prop:parity} (3),
	\begin{align*}
		g_l (\mu ; s)
		= s^2 \sum_{p=1}^{N} h_{l,p} (s) \, w^{-2 (s + p)}
			+ s^2 \, w^{-2s} \sum_{p > N} h_{l,p} (s) \, w^{-2p} ,
	\end{align*}
	and for $y := 2l / (3w) \leq 2/3$ we have $\bigl| \sum_{p > N} h_{l,p} (s) w^{-2p} \bigr| \leq M_K \sum_{p > N} y^{2p} \leq \frac{9}{5} M_K y^{2N+2}$ ($s \in K$).
	Hence each term of
	\begin{align*}
		\rho (s) := \sum_{w_{\mu} \geq l} w_{\mu}^{-2s} \sum_{p > N} h_{l,p} (s) \, w_{\mu}^{-2p}
	\end{align*}
	is bounded by $C_K w_{\mu}^{-2 \Real s - 2N - 2}$.
	By $w_{\mu}^2 \geq \mu$ and \cref{prop:heat} (2), $\rho$ converges absolutely and uniformly on any compact subset of $\Real s + N + 1 > n + 1/2$, that is, of $\Real s > -1/2$, and is holomorphic there.
	Moreover, $Z (u) := \sum_{w_{\mu} \geq l} w_{\mu}^{-2u}$ is obtained from $\zeta ( P_l + l^2/4 |_{\cE^j} ) (u)$ by removing finitely many terms (the eigenvalues with $w < l$, including the eigenvalue $w = l/2$ coming from the kernel of $P_l$).
	By \cref{prop:heat} (2), $Z$ is a meromorphic function on $\mathbb{C}$, and since $d = 2n+1$ is odd, it is holomorphic at all integers.
	For $\Real s > n + 1/2$, by absolute convergence,
	\begin{align*}
		X_{l,j} (s)
		= \sum_{w_{\mu} < l} g_l (\mu ; s)
		+ s^2 \sum_{p=1}^{N} h_{l,p} (s) \, Z (s + p)
		+ s^2 \rho (s) .
	\end{align*}
	The right-hand side is meromorphic on $\Real s > -1/2$ and holomorphic near $s = 0$ ($Z (s + p)$ is holomorphic since $s + p$ is close to the integer $p$).
	Since the second and third terms on the right-hand side are divisible by $s^2$, we obtain the assertion.
\end{proof}

\begin{proof}[Proof of \cref{thm:main}]
	For $\Real s > n + 1/2$, by \cref{thm:exact} and \cref{prop:resummation},
	\begin{align}
		\kappa_{\deRham} (s) - \kappa_{\RN} (s)
		= Y (s) - \sum_{l=1}^{n} \sum_{j=0}^{n-l} (-1)^j (n-l+1-j) \, X_{l,j} (s) ,
		\label{eq:final}
	\end{align}
	where $Y (s) := \sum_{k=0}^{n} (-1)^k b_k \sum_{r=1}^{n-k} \bigl( r (n-k-r+1) \bigr)^{-s}$.
	$Y$ is an entire function, and by \cref{prop:X-continuation} the right-hand side extends meromorphically to $\Real s > -1/2$ and is holomorphic near $s = 0$.
	Since $\kappa_{\deRham}$ is meromorphic on the whole of $\mathbb{C}$ and holomorphic at $s = 0$ (\cref{prop:heat}), $\kappa_{\RN} = \kappa_{\deRham} - ( \text{right-hand side} )$ extends meromorphically to $\Real s > -1/2$, and $\kappa_{\deRham} - \kappa_{\RN}$ is holomorphic near $s = 0$.
	In particular, $\kappa_{\RN}$ is holomorphic at $s = 0$.
	By \cref{prop:X-continuation},
	\begin{align*}
		\kappa_{\deRham} (0) - \kappa_{\RN} (0) & = Y (0) = \sum_{k=0}^{n} (-1)^k (n-k) \, b_k ,
		\\
		\kappa'_{\deRham} (0) - \kappa'_{\RN} (0) & = Y' (0)
		\\
		& = - \sum_{k=0}^{n} (-1)^k b_k \sum_{r=1}^{n-k} \log \bigl( r (n-k-r+1) \bigr)
		\\
		& = - 2 \sum_{k=0}^{n} (-1)^k b_k \log \bigl( (n-k)! \bigr)
	\end{align*}
	(since $\sum_{r=1}^{m} \log r = \sum_{r=1}^{m} \log (m - r + 1) = \log m!$).
	This gives (\ref{eq:main-value}) and (\ref{eq:main-derivative}).
	(\ref{eq:main-torsion}) follows from $\log T_{\RN} - \log T_{\deRham} = ( \kappa'_{\RN} (0) - \kappa'_{\deRham} (0) ) / 2 = \sum_{k} (-1)^k b_k \log ( (n-k)! )$.
\end{proof}

\subsection{\texorpdfstring{Proofs of \cref{cor:metric,cor:acyclic,cor:seifert}}{Proof of the corollaries}}
\label{subsec:proof-corollaries}

\begin{proof}[Proof of \cref{cor:metric}]
	By the main theorem of \cite{kitaoka2022harmonic}, on a compact Sasakian manifold the kernel of $\Delta_{\RN}$ and the kernel of $\Delta_{\deRham}$ coincide as spaces of differential forms in all degrees $0 \leq k \leq 2n+1$ (the same proof applies to the case with values in $E$, by looking at each component in a parallel frame).
	In degrees $k \leq n$, this also follows from the argument of this paper, by \cref{cor:betti} and \cref{prop:dR-eigen}.
	Hence, since the natural isomorphism (induced by the projection $P$ in degrees $k \leq n$ and by the inclusion $\cE^k (M , E) \subset \Omega^k (M , E)$ in degrees $k \geq n+1$ \cite{rumin1994formes}*{p.~286}) maps a form which is harmonic for both Laplacians to itself, the two $L_2$ metrics $| - |_{L_2 (\cE^{\bullet})}$ and $| - |_{L_2}$ coincide under the natural isomorphism, and the claimed equality follows from (\ref{eq:main-torsion}).
	By the theorem of Cheeger \cite{cheeger1979analytic} and M\"uller \cite{muller1978analytic}, the Ray-Singer metric $\| - \|_{\deRham}$ equals the Reidemeister metric and does not depend on the Riemannian metric.
	Since the $b_k$ are also topological invariants, $\| - \|_{\RN}$ does not depend on the Sasakian structure.
\end{proof}

The proof of \cref{cor:seifert} uses the following result of Rumin.
The Laplacian $\mathbf{\Delta}_Q$ of the contact complex in Rumin \cite{rumin2024topological} is defined from the differentials of the Rumin complex multiplied by $1 / \sqrt{n-p}$ on $\cE^p$ ($p < n$), using the metric $g = d \theta ( - , J - ) + \theta^2$, as $( d_Q \delta_Q )^2 + ( \delta_Q d_Q )^2$ for $p < n$ and $( d_Q \delta_Q )^2 + D^{\adjoint} D$ for $p = n$ (equations (19), (26), (27) of that paper).
This coincides with our $\Delta_{\RN}$.
The function $Z (s) := \sum_{k=0}^{n} (-1)^k (n+1-k) \zeta ( \mathbf{\Delta}_Q |_{\cE^k} ) (s)$ of that paper equals $- \kappa_{\RN} (s)$, and $T_Q := \exp ( - Z' (0) / 2 ) = T_{\RN}$.

\begin{proposition}[\cite{rumin2024topological}*{Theorem 3.6, Corollary 3.7}; theorem numbers refer to arXiv v2]
	\label{prop:rumin-seifert}
	Let $M$, $E$, and the notation be as in \cref{cor:seifert}, and assume that there are only finitely many exceptional orbits and that $\ell (f) = 2 \pi$.
	Then the following hold.
	\begin{enumerate}
		\item[(1)]
		$\kappa_{\RN} (0) = \chi'$.
		\item[(2)]
		The contact torsion is given by
		\begin{align*}
			T_{\RN} (M , E)
			=
				(2 \pi)^{\chi'}
				\, \bigl| \det ( \rho (f)^{\perp} - \Id ) \bigr|^{\chi (N^*)}
				\prod_{i=1}^{l} \frac{ | \det ( \rho (f_i)^{\perp} - \Id ) | }{ \alpha_i^{\dim V_{f_i}^1} } .
		\end{align*}
	\end{enumerate}
\end{proposition}

\begin{proof}[Proof of \cref{cor:seifert}]
	When $\ell (f) = 2 \pi$, the assertion follows from \cref{prop:rumin-seifert} (2) and (\ref{eq:main-torsion}).

	We pass to general $\ell (f)$.
	For $c > 0$, replace the contact form by $c \, \theta$ while keeping $J$.
	The metric becomes $c \, d \theta ( - , J - ) + c^2 \theta^2$.
	$d_{\Rumin}$ and $D$ do not depend on the contact form \cite{rumin1994formes}.
	The pointwise squared norm is multiplied by $c^{-k}$ on $\cE^k$ ($k \leq n$) and by $c^{-n-2}$ on $\cE^{n+1} = \theta \wedge \cE^n$, and the volume element is multiplied by $c^{n+1}$.
	Hence $d_{\RN} d_{\RN}^{\adjoint}$ and $d_{\RN}^{\adjoint} d_{\RN}$ are multiplied by $c^{-1}$, $D^{\adjoint} D$ by $c^{-2}$, and $\Delta_{\RN}$ becomes $c^{-2} \Delta_{\RN}$.
	Therefore $\kappa_{\RN} (s)$ becomes $c^{2s} \kappa_{\RN} (s)$, and $T_{\RN}$ is multiplied by $c^{\kappa_{\RN} (0)} = c^{\chi'}$ (\cref{prop:rumin-seifert} (1)).
	Since $\ell (f)$ is multiplied by $c$, by \cref{prop:rumin-seifert} (2) for general $\ell (f)$ we have
	$T_{\RN} = \ell (f)^{\chi'} | \det ( \rho (f)^{\perp} - \Id ) |^{\chi (N^*)} \bigl( \prod_i | \det ( \rho (f_i)^{\perp} - \Id ) | \, \alpha_i^{- \dim V_{f_i}^1} \bigr)$
	($\chi (N^*)$, $\alpha_i$, $\rho (f)$, and $\rho (f_i)$ do not depend on $c$).
	The assertion follows from this and (\ref{eq:main-torsion}).
\end{proof}

\begin{proof}[Proof of \cref{cor:acyclic}]
	If $E$ is acyclic, then $b_k = 0$, and $T_{\RN} = T_{\deRham}$ by (\ref{eq:main-torsion}).
	By the theorem of Cheeger \cite{cheeger1979analytic} and M\"uller \cite{muller1978analytic}, $T_{\deRham}$ equals the Reidemeister torsion.
\end{proof}

\begin{remark}
	\label{rem:kappa-E-zero}
	On a closed manifold of odd dimension, $\zeta ( \Delta_{\deRham} |_{\Omega^q} ) (0) = - b_q$.
	Indeed, by \cite{gilkey1984invariance}*{Lemma 1.10.1} and the remark after it, $\zeta ( \Delta_{\deRham} |_{\Omega^q} ) (0)$ is the coefficient of $t^0$ in the asymptotic expansion of the heat kernel minus $\dim \Ker ( \Delta_{\deRham} |_{\Omega^q} )$; since the dimension is odd this coefficient vanishes \cite{gilkey1984invariance}*{Lemma 1.7.4 (d)}, and $\dim \Ker ( \Delta_{\deRham} |_{\Omega^q} ) = b_q$ by the Hodge decomposition.
	From this and Poincar\'e duality $b_q = b_{2n+1-q}$ (by $E^* \cong \overline{E}$ and complex conjugation) we get $\kappa_{\deRham} (0) = \sum_{k=0}^{n} (-1)^k (2n - 2k + 1) b_k$, and together with (\ref{eq:main-value}) we obtain
	$\kappa_{\RN} (0) = \sum_{k=0}^{n} (-1)^k (n - k + 1) b_k$.
	That is, $\kappa_{\RN}$ including the dimensions of the kernels (with the convention $0^{-s} := 1$) vanishes at the origin.
	On CR Seifert manifolds, Rumin showed in \cite{rumin2024topological}*{Theorem 3.6} that $Z (0) = - \sum_{k=0}^{n} (-1)^k (n+1-k) b_k$ for $Z (s) := \sum_{k=0}^{n} (-1)^k (n+1-k) \zeta ( \mathbf{\Delta}_Q |_{\cE^k} ) (s)$.
	Since $\mathbf{\Delta}_Q$ coincides with our $\Delta_{\RN}$ (see the proof of \cref{cor:seifert}), $Z = - \kappa_{\RN}$, which is consistent with the above equality.
\end{remark}

\section*{Acknowledgement}
The author is very grateful to his former supervisor Professor Kengo Hirachi for introducing him to this subject and for helpful comments.
The author also thanks Pierre Albin and Hadrian Quan for checking the computations in \cref{sec:albin-quan} and for helpful comments.
This work was supported by the program for Leading Graduate Schools, MEXT, Japan.

\section*{Use of AI}
The author used Claude Opus 5.5 and Claude Opus 5.6, large language models developed by Anthropic, in the preparation of this paper.
It was used to check the relevant parts of the cited references, to draft parts of the proofs and supplementary explanations, and to edit the \LaTeX{} manuscript.
The author has checked all AI-generated content and takes full responsibility for the content of this paper.

\bibliographystyle{plain}
\bibliography{ref}

@book{bertin2002introduction,
  author    = {Bertin, Jos{\'e} and Demailly, Jean-Pierre and Illusie, Luc and Peters, Chris},
  title     = {Introduction to {H}odge theory},
  series    = {SMF/AMS Texts and Monographs},
  volume    = {8},
  publisher = {Soci{\'e}t{\'e} Math{\'e}matique de France},
  year      = {2002},
  isbn      = {0-8218-2040-0},
}

@article{cheeger1979analytic,
  author   = {Cheeger, Jeff},
  title    = {Analytic torsion and the heat equation},
  journal  = {Ann. of Math. (2)},
  volume   = {109},
  number   = {2},
  pages    = {259--321},
  year     = {1979},
  issn     = {0003-486X},
  doi      = {10.2307/1971113},
}

@article{muller1978analytic,
  author   = {M{\"u}ller, Werner},
  title    = {Analytic torsion and {$R$}-torsion of {R}iemannian manifolds},
  journal  = {Adv. Math.},
  volume   = {28},
  number   = {3},
  pages    = {233--305},
  year     = {1978},
  issn     = {0001-8708},
  doi      = {10.1016/0001-8708(78)90116-0},
}

@article{ray1971rtorsion,
  author   = {Ray, Daniel B. and Singer, Isadore M.},
  title    = {{$R$}-torsion and the {L}aplacian on {R}iemannian manifolds},
  journal  = {Adv. Math.},
  volume   = {7},
  pages    = {145--210},
  year     = {1971},
  issn     = {0001-8708},
  doi      = {10.1016/0001-8708(71)90045-4},
}

@article{reidemeister1935uberdeckungen,
  author   = {Reidemeister, Kurt},
  title    = {{\"U}berdeckungen von {K}omplexen},
  journal  = {J. Reine Angew. Math.},
  volume   = {173},
  pages    = {164--173},
  year     = {1935},
  issn     = {0075-4102},
  language = {German},
  doi      = {10.1515/crll.1935.173.164},
}

@article{rumin1994formes,
  author   = {Rumin, Michel},
  title    = {Formes diff{\'e}rentielles sur les vari{\'e}t{\'e}s de contact},
  journal  = {J. Differential Geom.},
  volume   = {39},
  number   = {2},
  pages    = {281--330},
  year     = {1994},
  issn     = {0022-040X},
  language = {French},
  doi      = {10.4310/jdg/1214454873},
}

@article{rumin2000subriemannian,
  author   = {Rumin, Michel},
  title    = {Sub-{R}iemannian limit of the differential form spectrum of contact manifolds},
  journal  = {Geom. Funct. Anal.},
  volume   = {10},
  number   = {2},
  pages    = {407--452},
  year     = {2000},
  issn     = {1016-443X},
  doi      = {10.1007/s000390050013},
}

@article{rumin2024topological,
  author  = {Rumin, Michel},
  title   = {Topological and dynamical aspects of some spectral invariants of contact manifolds with a circle action},
  journal = {J. Inst. Math. Jussieu},
  volume  = {25},
  number  = {4},
  pages   = {2147--2185},
  year    = {2026},
  doi     = {10.1017/S1474748026101807},
  note    = {arXiv:2409.11787v2},
}

@article{rumin2012analytic,
  author   = {Rumin, Michel and Seshadri, Neil},
  title    = {Analytic torsions on contact manifolds},
  journal  = {Ann. Inst. Fourier (Grenoble)},
  volume   = {62},
  number   = {2},
  pages    = {727--782},
  year     = {2012},
  issn     = {0373-0956},
  doi      = {10.5802/aif.2693},
}

@book{tanaka1975differential,
  author    = {Tanaka, Noboru},
  title     = {A differential geometric study on strongly pseudoconvex manifolds},
  series    = {Lectures in Mathematics, Department of Mathematics, Kyoto University},
  volume    = {9},
  publisher = {Kinokuniya Book-Store Co., Ltd.},
  address   = {Tokyo},
  year      = {1975},
}

@article{kitaoka2020analytic,
  author  = {Kitaoka, Akira},
  title   = {Analytic torsions associated with the {R}umin complex on contact spheres},
  journal = {Internat. J. Math.},
  volume  = {31},
  number  = {13},
  pages   = {2050112},
  year    = {2020},
  doi     = {10.1142/S0129167X20501128},
}

@article{kitaoka2022ray,
  author  = {Kitaoka, Akira},
  title   = {Ray--{S}inger torsion and the {R}umin {L}aplacian on lens spaces},
  journal = {SIGMA Symmetry Integrability Geom. Methods Appl.},
  volume  = {18},
  pages   = {Paper No. 091},
  year    = {2022},
  doi     = {10.3842/SIGMA.2022.091},
}

@article{kitaoka2022harmonic,
  author  = {Kitaoka, Akira},
  title   = {Harmonic forms and the {R}umin complex on {S}asakian manifolds},
  journal = {Osaka J. Math.},
  year    = {2027},
  note    = {to appear, arXiv:2204.03446},
}

@article{albin2019sub,
  author  = {Albin, Pierre and Quan, Hadrian},
  title   = {Sub-{R}iemannian limit of the differential form heat kernels of contact manifolds},
  journal = {Int. Math. Res. Not. IMRN},
  volume  = {2022},
  number  = {8},
  pages   = {5818--5881},
  year    = {2022},
  doi     = {10.1093/imrn/rnaa270},
}

@misc{henningsen2026analytic,
  author = {Henningsen, Niklas},
  title  = {Analytic torsion for symmetric contact manifolds},
  year   = {2026},
  note   = {arXiv:2609.13952},
}

@article{case2025bigraded,
  author  = {Case, Jeffrey S.},
  title   = {The bigraded {R}umin complex via differential forms},
  journal = {Mem. Amer. Math. Soc.},
  volume  = {305},
  number  = {1538},
  year    = {2025},
  doi     = {10.1090/memo/1538},
}

@incollection{fried1988counting,
  author    = {Fried, David},
  title     = {Counting circles},
  booktitle = {Dynamical systems},
  editor    = {Alexander, James C.},
  series    = {Lecture Notes in Math.},
  volume    = {1342},
  pages     = {196--215},
  publisher = {Springer, Berlin},
  year      = {1988},
  doi       = {10.1007/BFb0082832},
}

@article{ponge2007noncommutative,
  author  = {Ponge, Rapha{\"e}l},
  title   = {Noncommutative residue for {H}eisenberg manifolds. {A}pplications in {CR} and contact geometry},
  journal = {J. Funct. Anal.},
  volume  = {252},
  number  = {2},
  pages   = {399--463},
  year    = {2007},
}

@article{ponge2008heisenberg,
  author  = {Ponge, Rapha{\"e}l},
  title   = {Heisenberg calculus and spectral theory of hypoelliptic operators on {H}eisenberg manifolds},
  journal = {Mem. Amer. Math. Soc.},
  volume  = {194},
  number  = {906},
  year    = {2008},
}

@book{gilkey1984invariance,
  author    = {Gilkey, Peter B.},
  title     = {Invariance theory, the heat equation, and the {A}tiyah--{S}inger index theorem},
  publisher = {Publish or Perish},
  address   = {Wilmington, DE},
  year      = {1984},
  isbn      = {0-914098-20-9},
}

@article{webster1978pseudo,
  author  = {Webster, Sidney M.},
  title   = {Pseudo-{H}ermitian structures on a real hypersurface},
  journal = {J. Differential Geom.},
  volume  = {13},
  number  = {1},
  pages   = {25--41},
  year    = {1978},
  issn    = {0022-040X},
}

\appendix

\section{On equation (4) of Albin-Quan}
\label{sec:albin-quan}

In this appendix, let $(M , H)$ be a compact contact manifold of dimension $2n+1$, $\theta$ a contact form, $J$ an almost complex structure associated with $\theta$, and $E$ a flat unitary vector bundle, and let the metric be as in \cref{subsec:contact} (we do not assume the Sasakian condition).
Let $\kappa_{\RN}$, $T_{\RN}$, $\kappa_{\deRham}$, $T_{\deRham}$, and $b_k$ be as in \cref{sec:introduction}.
Moreover, write $\Delta_{\mathrm{RS}}$ for the Laplacian of \cref{def:rumin-laplacian} with $a_k = 1$ for all $k$, and put
\begin{align*}
	\kappa_{\mathrm{RS}} (s)
	& :=
		\sum_{k=0}^{n} (-1)^{k+1} (n+1-k) \, \zeta ( \Delta_{\mathrm{RS}} |_{\cE^k (M , E)} ) (s) ,
	\\
	T_{\mathrm{RS}} & := \exp ( \kappa_{\mathrm{RS}}' (0) / 2 ) .
\end{align*}
$T_{\mathrm{RS}}$ corresponds, up to differences of conventions, to the contact torsion of Rumin-Seshadri \cite{rumin2012analytic} (see \cite{albin2019sub}, Remark 3).

Put $\| - \|_{\mathrm{RS}} := T_{\mathrm{RS}}^{-1} | - |_{L_2 (\cE^{\bullet})}$ on $\det H^{\bullet} (M ; E)$.
Since $\Delta_{\mathrm{RS}}$ and $\Delta_{\RN}$ have the same kernel, $| - |_{L_2 (\cE^{\bullet})}$ is the same for both, and
\begin{align}
	\log \| - \|_{\mathrm{RS}} - \log \| - \|_{\RN} = \log T_{\RN} - \log T_{\mathrm{RS}} .
	\label{eq:RS-metric}
\end{align}
The result of Albin and Quan mentioned in \cref{sec:introduction} (\cite{albin2019sub}, Corollary 3) says that $\log \| - \|_{\deRham} - \log \| - \|_{\mathrm{RS}}$ is (up to differences of conventions) a local term, that is, the integral of a universal polynomial in local invariants of the metric.
Equation (4) in the introduction of that paper gives $\log T_{\RN} - \log T_{\mathrm{RS}}$ as a local term.
Below we show that, when the torsions are compared as numbers, this difference is the sum of a local term and a term given by the Betti numbers (the latter vanishes if $E$ is acyclic).

\paragraph{The relation between $\kappa_{\RN}$ and $\kappa_{\mathrm{RS}}$.}
For $0 \leq k \leq n-1$ put $\mu_k (s) := \zeta ( d_{\Rumin}^{\adjoint} d_{\Rumin} |_{\cE^k (M , E)} ) (s)$, and put $\nu (s) := \zeta ( D^{\adjoint} D |_{\cE^n (M , E)} ) (s)$ (here $\zeta$ is the sum over nonzero eigenvalues only).
By $d_{\Rumin}^2 = 0$ and $D d_{\Rumin} = 0$, on each $\cE^k$ the ranges of the terms of type $d d^{\adjoint}$ and of type $d^{\adjoint} d$ are orthogonal.
Also, the nonzero eigenvalues of $d_{\Rumin} d_{\Rumin}^{\adjoint} |_{\cE^{k+1}}$ and $d_{\Rumin}^{\adjoint} d_{\Rumin} |_{\cE^k}$ coincide with multiplicity.
Since $d_{\RN} = a_k d_{\Rumin}$, for $0 \leq k \leq n-1$ we have
$\zeta ( \Delta_{\RN} |_{\cE^k} ) (s) = a_k^{-4s} \mu_k (2s) + a_{k-1}^{-4s} \mu_{k-1} (2s)$ ($\mu_{-1} := 0$), and
$\zeta ( \Delta_{\RN} |_{\cE^n} ) (s) = a_{n-1}^{-4s} \mu_{n-1} (2s) + \nu (s)$.
The coefficients of $\mu_k$ combine into $(-1)^{k+1} (n+1-k) + (-1)^{k+2} (n-k) = (-1)^{k+1}$, and since $a_k^{-4s} = (n-k)^{2s}$,
\begin{align*}
	\kappa_{\RN} (s)
	& =
		\sum_{k=0}^{n-1} (-1)^{k+1} (n-k)^{2s} \mu_k (2s) + (-1)^{n+1} \nu (s) ,
	\\
	\kappa_{\mathrm{RS}} (s)
	& =
		\sum_{k=0}^{n-1} (-1)^{k+1} \mu_k (2s) + (-1)^{n+1} \nu (s) .
\end{align*}
Similarly, for $0 \leq j \leq n-1$ we have $\zeta ( \Delta_{\mathrm{RS}} |_{\cE^j} ) (s) = \mu_j (2s) + \mu_{j-1} (2s)$, so
\begin{align*}
	\mu_k (2s) = \sum_{j=0}^{k} (-1)^{k-j} \zeta ( \Delta_{\mathrm{RS}} |_{\cE^j} ) (s) .
\end{align*}

By \cref{prop:heat-rumin} (3), each $\zeta ( \Delta_{\mathrm{RS}} |_{\cE^j} ) (s)$ is holomorphic at $s = 0$, and we can write
\begin{align*}
	\zeta ( \Delta_{\mathrm{RS}} |_{\cE^j} ) (0) = c_j - \dim \Ker ( \Delta_{\mathrm{RS}} |_{\cE^j} ) ,
\end{align*}
where $c_j$ is the constant term of the asymptotic expansion of the heat trace $\Tr e^{-t \Delta_{\mathrm{RS}} |_{\cE^j}}$ as $t \to 0$, which is a local term (\cite{ponge2007noncommutative}*{Proposition 4.2 (3)}, \cite{rumin2012analytic}*{Proposition 11, Remark 12}).
Moreover, since the harmonic forms of the Rumin complex are isomorphic to the cohomology \cite{rumin1994formes}, $\dim \Ker ( \Delta_{\mathrm{RS}} |_{\cE^j} ) = b_j$.
Since $(n-k)^{2s} - 1$ vanishes at $s = 0$ and its derivative there is $2 \log (n-k)$,
\begin{align*}
	\kappa_{\RN}' (0) - \kappa_{\mathrm{RS}}' (0)
	& =
		2 \sum_{k=0}^{n-1} (-1)^{k+1} \log (n-k) \sum_{j=0}^{k} (-1)^{k-j} ( c_j - b_j )
	\\
	& =
		2 \sum_{j=0}^{n-1} (-1)^{j+1} \Bigl( \sum_{k=j}^{n-1} \log (n-k) \Bigr) ( c_j - b_j )
	\\
	& =
		2 \sum_{j=0}^{n-1} (-1)^{j+1} \log \bigl( (n-j)! \bigr) ( c_j - b_j ) .
\end{align*}
Therefore we obtain
\begin{align}
	\log T_{\RN} - \log T_{\mathrm{RS}}
	=
		\sum_{j=0}^{n-1} (-1)^{j+1} \log \bigl( (n-j)! \bigr) \, c_j
		+ \sum_{j=0}^{n} (-1)^j b_j \log \bigl( (n-j)! \bigr)
	\label{eq:AQ-corrected}
\end{align}
(the term with $j = n$ is $\log 0! = 0$).
The first term on the right-hand side is a local term, but the second is a term given by the Betti numbers, which vanishes if $E$ is acyclic or $n = 1$.

\paragraph{Comparison with the argument of \cite{albin2019sub}.}
Equation (7.1) at the end of Section 7 of \cite{albin2019sub} corresponds (up to differences of conventions) to the above computation with $c_j - b_j$ written as $\zeta ( \Delta_{\mathrm{RS}} |_{\cE^j} ) (0)$.
There $\zeta ( \Delta_{\mathrm{RS}} |_{\cE^j} ) (0)$ is treated as a local term; with the convention that the sum is over nonzero eigenvalues only, it is the sum of the local term $c_j$ and $- b_j$, and adding the contribution of the latter gives (\ref{eq:AQ-corrected}).
The difference caused by including or excluding the eigenvalue $0$ in the zeta function does not depend on $s$ (see the remark in Section 7 of that paper), but
in the above computation, because of the factor $(n-k)^{2s}$, the Betti numbers contained in $\mu_k (0)$ contribute to the derivative in $s$.

\paragraph{The Betti number term cannot be absorbed into a local term.}
If $n \geq 2$, the second term on the right-hand side of (\ref{eq:AQ-corrected}) cannot be absorbed into a local term.
Indeed, since flat bundles are locally trivial, a local term is determined by the metric and the rank of $E$ alone, whereas in the following example $\log T_{\RN} - \log T_{\deRham}$ changes while these are fixed.
Let $K = S^{2n+1} / \mathbb{Z}_p$ ($p \geq 2$) be a lens space with the Sasakian structure induced from the standard CR sphere.
The author \cite{kitaoka2022ray} showed that $T_{\RN} (K , E_{\alpha}) = n!^{\, \dim H^0 (K ; E_{\alpha})} \, T_{\deRham} (K , E_{\alpha})$ for the flat bundle $E_{\alpha}$ associated with any unitary representation $\alpha$.
For the trivial bundle of rank $1$ we have $\dim H^0 = 1$, and for the bundle associated with a nontrivial character $\dim H^0 = 0$, so with the same metric and the same rank, $\log T_{\RN} - \log T_{\deRham}$ takes the different values $\log n!$ and $0$.

\paragraph{Relation to \cref{thm:main}.}
Combining (\ref{eq:RS-metric}) and (\ref{eq:AQ-corrected}) with Corollary 3 of \cite{albin2019sub}, we obtain the form
\begin{align*}
	\log \| - \|_{\deRham} - \log \| - \|_{\RN}
	=
		( \text{local term} )
		+ \sum_{k=0}^{n} (-1)^k b_k \log \bigl( (n-k)! \bigr) .
\end{align*}
On Sasakian manifolds the harmonic forms of $\Delta_{\deRham}$ and $\Delta_{\RN}$ coincide \cite{kitaoka2022harmonic}, so the left-hand side equals $\log T_{\RN} - \log T_{\deRham}$.
\cref{thm:main} shows that on Sasakian manifolds this local term vanishes as a whole and only the Betti number term remains (the logarithm of (\ref{eq:main-torsion}) coincides with the second term on the right-hand side).

\end{document}